\documentclass[11pt]{article}

\usepackage[margin=1in]{geometry}
\usepackage{amsmath,amssymb,amsthm}
\usepackage{bm}
\usepackage{enumitem}
\usepackage{hyperref}
\usepackage[page,title]{appendix}
\usepackage{graphicx}
\usepackage{booktabs}

\hypersetup{
  hidelinks
}

\title{A Variational Lagrangian Flow-Map Discretization of Potential Mean-Field Games}
\author{Siting Liu\thanks{Department of Mathematics, University of California, Riverside,
  CA 92521, USA. Corresponding author (\href{mailto:sitingl@ucr.edu}{\texttt{sitingl@ucr.edu}}).}
  \and Yiwei Wang\thanks{Department of Mathematics, University of California, Riverside,
  CA 92521, USA (\texttt{yiweiw@ucr.edu}).}}

\newtheorem{remark}{Remark}
\newtheorem{proposition}{Proposition}
\newtheorem{corollary}{Corollary}

\newcommand{\R}{\mathbb{R}}
\newcommand{\E}{\mathbb{E}}
\newcommand{\dd}{\,\mathrm{d}}
\newcommand{\cF}{\mathcal{F}}
\newcommand{\cG}{\mathcal{G}}
\newcommand{\cJ}{\mathcal{J}}
\newcommand{\cL}{\mathcal{L}}
\newcommand{\cR}{\mathcal{R}}
\newcommand{\tr}{\mathrm{tr}}
\newcommand{\diver}{\nabla\cdot}

\newcommand{\x}{\bm{x}}
\newcommand{\X}{\bm{X}}
\newcommand{\vvec}{\bm{v}}
\newcommand{\Uvec}{\bm{U}}
\newcommand{\Fdg}{\mathsf{F}}

\begin{document}

\maketitle

\begin{abstract}

We develop a variational Lagrangian method for finite-horizon first-order potential mean-field games (MFGs). The flow map is discretized in time through a sequence of incremental maps, each given by the identity plus a displacement field. The population density is evaluated directly from the Jacobian determinant of the discrete flow map, without
density reconstruction from particle samples.
We establish a sufficient condition for global invertibility of the incremental maps and their within-step interpolants, and discuss the relation between Eulerian convexity and the global optimality of stationary flow maps. Using neural networks to parameterize the displacement fields,
we study the properties of the proposed discretization
through analytical and numerical examples.
For problems with repulsive Gaussian-kernel interactions,
we show that restricting the node marginals to the Gaussian
family leads to a strictly larger minimum of the discrete
action, even with Gaussian initial data and a Gaussian
terminal target.
We examine the accuracy of the method using problems with
exact flow maps and explore its application to a coupled
nonlocal problem in ten dimensions and crowd motion with penalized density
constraints.

\end{abstract}

\section{Introduction}\label{sec:introduction}

Mean-field games (MFGs), introduced independently by Lasry and Lions
\cite{lasry2006jeux,lasry2006jeux2} and by Huang, Malham\'e and Caines
\cite{huang2006large}, describe the evolution of large populations of agents who optimize their
individual objectives and interact only through the population distribution. In the limit of infinitely many agents, the resulting mean-field game equilibrium is characterized by a coupled system consisting of a
Hamilton--Jacobi--Bellman equation for the value function of a representative agent,
solved backward in time, and a Fokker--Planck or continuity equation for the
population density, solved forward. The framework has been applied to crowd motion
and evacuation planning \cite{lachapelle2011mean,burger2014mean}, to economics and
finance \cite{gueant2011mean,cardaliaguet2018mean}, to the control of epidemics and
of opinion dynamics \cite{lee2021controlling}, and, through its close relation to
optimal transport \cite{benamou2000computational}, to sampling and generative
modeling \cite{ruthotto2020machine,huang2023bridging}; we refer to
\cite{carmona2018probabilistic} for more details.

In this paper, we study \emph{potential}, or variational, mean-field games, which are closely related to mean-field control problems
\cite{benamou2017variational}. When the running and terminal couplings arise as the first variations of population functionals $\cF$ and $\cG$, respectively, one can formulate a Benamou--Brenier-type variational problem over a
density--velocity pair \cite{benamou2000computational}, whose smooth
minimizers satisfy the forward--backward MFG system. When $\cF$ and $\cG$ are
convex, the variational problem is convex in the density and momentum variables, and the first-order optimality conditions are also sufficient for global minimization.
We state the problem in Section~\ref{sec:background} and refer to it below
as \eqref{eq:eulerian-mfg}. The class includes density-constrained problems, in
which $\cF$ is the convex indicator of a pointwise cap on the density and the coupling
is a pressure supported on the saturated set.

Despite their elegant variational structure, potential mean-field
games remain computationally challenging, particularly in high
dimensions. Numerical methods typically proceed by discretizing
either the forward--backward system or the associated variational
problem (see \cite{achdou2020mean,lauriere2021numerical} for surveys).
Most classical methods are based on an Eulerian formulation, in
which the unknowns are represented on a spatial grid.
Monotone finite-difference schemes for the MFG system go back to
Achdou and Capuzzo-Dolcetta \cite{achdou2010mean} and have been
extended to the planning problem and to a range of couplings
\cite{achdou2012mean}. Semi-Lagrangian schemes
\cite{carlini2014fully} treat the Hamilton--Jacobi equation along
characteristics while keeping the density on a mesh.
For convex population potentials, the formulation in density and
momentum leads to a convex optimization problem, which can be solved
by augmented-Lagrangian and primal--dual splitting methods
\cite{benamou2015augmented,papadakis2014optimal}.
While these methods are supported by well-developed numerical
analysis, their reliance on spatial grids poses a significant
challenge in high dimensions, as the number of grid points grows
exponentially with the spatial dimension $d$ for a fixed resolution
in each coordinate.

An alternative to Eulerian grid-based methods is to adopt a
Lagrangian description, in which the population dynamics are
represented through the motion of individual agents.
Although the convexity of the Eulerian formulation does not
generally carry over to the Lagrangian formulation, the latter
incorporates the continuity equation into the kinematics
and avoids the need for a spatial grid. Several numerical approaches have been developed along these
lines. Sarrazin~\cite{sarrazin2022lagrangian} develops a
particle-based discretization of variational mean-field games
with congestion, approximating the population dynamics by a
finite set of agent trajectories and treating the congestion
penalty through a Wasserstein Moreau envelope, and proves
convergence of the discrete trajectories under conditions on the
discretization parameters. The two-rooms-and-a-corridor geometry of
Section~\ref{sec:corridor} is taken from that work.
Ruthotto et al.~\cite{ruthotto2020machine} parameterize the
value function by a neural network and compute agent
trajectories along the associated characteristics, penalizing
the Hamilton--Jacobi--Bellman residual along them.
Related mesh-free approaches include APAC-Net
\cite{lin2021alternating}, which trains two networks on the
min--max form of the problem, and the learning-based methods
analyzed by Carmona and Lauri\`ere
\cite{carmona2021convergence}. Rather than approximating individual trajectories, one can
directly approximate the flow map that transports the initial
population. This representation provides access not only to
the trajectories of individual agents but also to the local
deformation of the population through the Jacobian of the
flow map. In particular, the population density can be
evaluated directly through the change-of-variables formula,
without reconstructing the density from particle samples.
Huang et al.~\cite{huang2023bridging} adopt this approach
and identify the time-discrete flow with a normalizing flow
\cite{rezende2015variational,chen2018neural,grathwohl2019ffjord,onken2021otflow},
implemented with coupling-based layers.

In this paper, we develop a flow-map-based discretization of
potential mean-field games within the  variational Lagrangian
framework. Rather than approximating a finite collection of agent trajectories, we seek to approximate the flow map as a function of the Lagrangian coordinate $\X$.
The population
density is the pushforward of the initial density $\rho_0$
under the flow map $\x(\X,t)$ and is evaluated through the
change-of-variables formula
\[
    \rho(\x(\X,t),t)
    = \frac{\rho_0(\X)}{\det\nabla_{\X}\x(\X,t)}.
\]
The variational problem can therefore be formulated  in
terms of the flow map, with the running and terminal costs
expressed as integrals over a fixed reference domain.
An advantage of this formulation is that the sampled initial
positions serve only as quadrature points. Fresh samples can be drawn from
$\rho_0$ at each optimization iteration without changing the
parameterization of the flow map.

A central issue in a flow-map-based discretization is how to
represent large deformations while maintaining the global
invertibility of the flow map and allowing its Jacobian
determinant to be computed efficiently. Both are essential
for evaluating density-dependent costs through the
change-of-variables formula. In this work, we construct
the discrete flow map incrementally as
\[
    \x^{n+1}(\X)
    = \x^n(\X)
    + \tau\Uvec_\theta^n(\x^n(\X)),
    \qquad
    \x^0(\X)=\X,
\]
where $\tau$ is the time step and $\Uvec_\theta^n$ is
a displacement field parameterized by a neural network.
This representation allows a large deformation to be built
from a sequence of small incremental maps. A sufficient
condition for each incremental map and its within-step
interpolants to be globally invertible and orientation-preserving
is $\tau L<1$, where $L$ is a Lipschitz bound on the displacement
fields (Proposition~\ref{prop:positivity}, see
also~\cite{behrmann2019invertible}). Differentiating the
discrete flow map with respect to $\X$, we obtain a recursive
formula for the deformation gradient and its determinant.
Unlike an approximation based on the time integration of
the velocity divergence, this construction preserves the
change-of-variables relation exactly at the discrete level,
provided that the maps are orientation-preserving
diffeomorphisms. In practice, we do not impose the sufficient
invertibility condition during training. Instead, we use
penalties to discourage loss of Jacobian positivity and
check the determinants at sampled points in the numerical
experiments.

Another important issue is the optimality of the solutions
obtained from the Lagrangian variational formulation.
Although the Lagrangian action is generally nonconvex,
the convexity of the Eulerian formulation can still be used
to study the global optimality of stationary flow maps.
We discuss this connection in both the continuous and
time-discrete settings in Remarks~\ref{rem:continuous-optimality} and~\ref{rem:discrete-optimality}. These arguments
concern the variational problem over flow maps rather than
the optimization over neural network parameters.

We study the properties of the proposed discretization
through a series of analytical and numerical examples.
We first consider problems with exact affine and non-affine
flow maps to examine the accuracy of the computed maps
and the density evaluation through the deformation gradient.
For Gaussian initial data and repulsive Gaussian-kernel
interactions, we construct endpoint-preserving perturbations
of nondegenerate affine paths that strictly decrease the
discrete action while preserving global invertibility.
With a Gaussian terminal target, the minimum of the discrete
action over paths with Gaussian marginals is strictly larger
than the unrestricted infimum.
This result illustrates the need for nonlinear flow-map
approximations even when both the initial density and the
terminal target are Gaussian. For the two-dimensional nonlocal problem, we further establish
a quantitative bound on the gap between the minimum over
Gaussian marginal paths and the unrestricted infimum.
The constructed non-affine paths serve as analytical
comparison paths for the numerical solutions.
We also compare the proposed discretization with a
coupling-based flow of the type used
in~\cite{huang2023bridging}.
Further numerical examples include a coupled nonlocal problem
in ten dimensions and
a crowd motion problem with penalized density constraints.

The rest of the paper is organized as follows.
Section~\ref{sec:background} reviews the Eulerian and Lagrangian
formulations of potential mean-field games.
Section~\ref{sec:residual} introduces the flow-map discretization
and derives the discrete variational formulation.
Section~\ref{sec:geometry} examines the geometric properties of
the discrete flow maps and presents the numerical algorithm,
including its implementation for Gaussian source and target
distributions (Section~\ref{sec:gaussian-training}).
Section~\ref{sec:validation} studies the discretization through
analytical and numerical examples.
Section~\ref{sec:discussion} concludes the paper.
Appendix~\ref{app:nonlocal-comparators} provides the supporting
analytical calculations, and Appendix~\ref{app:numerical-details}
contains additional details of the numerical experiments.

\section{Mathematical background}\label{sec:background}

In this section, we briefly review the Eulerian and Lagrangian formulations of variational mean-field games and mean-field control problems. %

\subsection{Potential mean-field games and mean-field control}\label{sec:eulerian}

We are interested in finite-horizon mean-field games and mean-field control problems of the form
\begin{equation}\label{eq:eulerian-mfg}
  \min_{(\rho,\vvec)}
  \int_0^T \int_{\R^d} \frac12 |\vvec(\x,t)|^2 \,\rho(\x,t)\,\dd\x\dd t
  + \int_0^T \cF\bigl[\rho(\cdot,t)\bigr]\,\dd t
  + \cG\bigl[\rho(\cdot,T)\bigr],
\end{equation}
where $\rho(\x,t)$ evolves according to the continuity equation
\begin{equation}\label{eq:continuity}
  \partial_t\rho + \diver(\rho\vvec) = 0,
  \qquad
  \rho(\cdot,0)=\rho_0.
\end{equation}
Here, $\cF$ and $\cG$ denote the running and terminal cost functionals, respectively, acting on the spatial density. We use $\rho_0$ to denote both the initial distribution and its density.
In terms of the momentum $\bm m=\rho\vvec$, the kinetic term of
\eqref{eq:eulerian-mfg} is $\int_0^T\!\int_{\R^d}|\bm m|^2/(2\rho)\dd\x\dd t$,
which is jointly convex in $(\rho,\bm m)$, and \eqref{eq:continuity} becomes the
linear constraint $\partial_t\rho+\diver\bm m=0$. Problem \eqref{eq:eulerian-mfg}
is therefore convex in $(\rho,\bm m)$ whenever $\cF$ and $\cG$ are convex in
$\rho$ \cite{benamou2000computational}.

Introducing a Lagrange multiplier $\phi$ to enforce the continuity equation
\eqref{eq:continuity}, we define the Lagrangian functional
\begin{equation}\label{eq:augmented-cost}
  \widetilde{\cJ}[\rho,\vvec;\phi]
  =
  \int_0^T\!\!\int_{\R^d}
  \left[
    \frac12|\vvec(\x,t)|^2\rho(\x,t)
    +
    \phi\,\bigl(\partial_t\rho + \diver(\rho\vvec)\bigr)
  \right]\dd\x\dd t
  +
  \int_0^T \cF\bigl[\rho(\cdot,t)\bigr]\,\dd t
  +
  \cG\bigl[\rho(\cdot,T)\bigr].
\end{equation}
The derivation that follows is formal. We assume that all fields are smooth and that $\rho$ is strictly positive, with enough decay at infinity that the spatial boundary terms below
vanish.

Taking the first variation with respect to $\rho$, while keeping $\vvec$ and $\phi$ fixed,
and integrating by parts in time and space, we obtain
\begin{equation}\label{eq:variation-rho}
  \begin{aligned}
    \delta_\rho\widetilde{\cJ}\,[\delta\rho]
    &=
    \int_0^T\!\!\int_{\R^d}
    \left[
      \frac12|\vvec|^2\,\delta\rho
      +
      \phi\,\partial_t(\delta\rho)
      +
      \phi\,\diver(\vvec\,\delta\rho)
      +
      \frac{\delta\cF}{\delta\rho}\,\delta\rho
    \right]\dd\x\dd t
    +
    \int_{\R^d}\frac{\delta\cG}{\delta\rho}\,\delta\rho(\cdot,T)\,\dd\x
    \\[1mm]
    &=
    \int_0^T\!\!\int_{\R^d}
    \left[
      \frac12|\vvec|^2
      -
      \partial_t\phi
      -
      \vvec\cdot\nabla\phi
      +
      \frac{\delta\cF}{\delta\rho}
    \right]\delta\rho\,\dd\x\dd t
    +
    \int_{\R^d}
    \left[
      \phi(\cdot,T) + \frac{\delta\cG}{\delta\rho}\bigl[\rho(\cdot,T)\bigr]
    \right]\delta\rho(\cdot,T)\,\dd\x .
  \end{aligned}
\end{equation}
Here, the perturbation $\delta\rho$ satisfies $\delta\rho(\cdot,0)=0$, since the initial
density is prescribed, while its terminal value $\delta\rho(\cdot,T)$ is unrestricted.
Since $\delta\rho$ is arbitrary in $\R^d\times(0,T)$ and at $t=T$, $\phi(\x,t)$ satisfies
\begin{equation}\label{eq:variation-rho-euler}
\begin{cases}
  \partial_t\phi
  =
  \dfrac12|\vvec|^2
  -
  \vvec\cdot\nabla\phi
  +
  \dfrac{\delta\cF}{\delta\rho},
  & t\in(0,T),
  \\[2mm]
  \phi(\x, T) = -\dfrac{\delta\cG}{\delta\rho}\bigl[\rho(\cdot,T)\bigr](\x).
\end{cases}
\end{equation}
Similarly, taking the first variation with respect to $\vvec$ and integrating by parts gives
\begin{equation}\label{eq:variation-v}
  \rho\,\vvec = \rho\,\nabla\phi,
  \qquad t\in(0,T),
\end{equation}
so $\vvec=\nabla\phi$ wherever $\rho>0$: the optimal velocity field is a gradient, and $-\phi$ is the
value function of a representative agent.
Substituting \eqref{eq:variation-v} into \eqref{eq:variation-rho-euler}, the two quadratic terms
combine into $-\frac12|\nabla\phi|^2$, and $\phi$ solves the Hamilton--Jacobi equation
\begin{equation}\label{eq:hj}
  \partial_t\phi + \frac12|\nabla\phi|^2 = \frac{\delta\cF}{\delta\rho}.
\end{equation}
The optimality system of \eqref{eq:eulerian-mfg} is therefore the forward--backward system
\begin{equation}\label{eq:mfg-system}
\begin{cases}
  \partial_t\rho + \diver(\rho\,\nabla\phi) = 0,
  & t\in(0,T),
  \\[1mm]
  \partial_t\phi + \frac12|\nabla\phi|^2 = \dfrac{\delta\cF}{\delta\rho},
  & t\in(0,T),
  \\[1mm]
  \rho(\cdot,0)=\rho_0,
  \qquad
  \phi(\x,T) = -\dfrac{\delta\cG}{\delta\rho}\bigl[\rho(\cdot,T)\bigr](\x),
  &
\end{cases}
\end{equation}
a continuity equation carrying the density forward from the initial configuration, and a
Hamilton--Jacobi equation carrying the multiplier backward from the terminal coupling, the two
coupled through $\nabla\phi$ and through $\delta\cF/\delta\rho$. Forward--backward solvers work directly with \eqref{eq:mfg-system}; in the potential setting it is the formal optimality system of
\eqref{eq:eulerian-mfg}, whose minimization we discretize.

Taking the gradient of \eqref{eq:hj} and using $\vvec=\nabla\phi$ once more gives the form of the
optimality condition that transfers directly to the Lagrangian frame,
\begin{equation}\label{eq:v-equation}
  \partial_t\vvec + (\vvec\cdot\nabla)\vvec
  =
  \nabla\frac{\delta\cF}{\delta\rho}, \qquad t \in (0, T).
\end{equation}
Its left-hand side is the material derivative $\frac{\dd}{\dd t}\vvec(\x(\X,t),t)$ along the
trajectory of the agent starting at $\X$, so \eqref{eq:v-equation} says that an agent accelerates only
under the running coupling. In particular, when $\cF\equiv0$ equation \eqref{eq:v-equation} is the
inviscid Burgers equation: each agent keeps its velocity and trajectories are straight lines, which
is related to the Benamou--Brenier formulation of optimal transport \cite{benamou2000computational} when
$\cG$ prescribes the terminal density.

\subsection{Lagrangian formulation}\label{sec:formulation}

Now, we consider the Lagrangian formulation of \eqref{eq:eulerian-mfg}.
Assuming that $\vvec$ is sufficiently regular, we can define a flow map
\cite{gurtin1981introduction} generated by $\vvec$ through
\begin{equation}\label{eq:flow-map}
\begin{cases}
\displaystyle
\frac{\dd}{\dd t}\x(\X,t)
=
\vvec(\x(\X,t),t),\\[1mm]
\x(\X,0)=\X.
\end{cases}
\end{equation}
Here, $\X\in\R^d$ is the Lagrangian (material) coordinate, the initial position of an agent, and $\x$ is the Eulerian (spatial) coordinate.
For a fixed $\X$, the curve $t\mapsto\x(\X,t)$ is the trajectory of the agent
initially located at $\X$. For a fixed $t$, the flow map $\x(\cdot,t)$ is a
diffeomorphism from the reference configuration, occupied by the population at $t=0$, onto its current configuration at
time $t$, and \emph{determines} $\rho(\x,t)$ through the kinematics.
Quantities written as functions of $(\X,t)$ are in the Lagrangian
description, and those written as functions of $(\x,t)$ are in the Eulerian
description. We call the domain of $\X$ the reference domain.
More specifically, for a given flow map $\x(\X, t)$, let
\begin{equation}\label{eq:deformation-gradient}
\Fdg(\X,t):=\nabla_{\X}\x(\X,t),
\qquad
J(\X,t):=\det\Fdg(\X,t).
\end{equation}
If $\x(\cdot,t)$ is an orientation-preserving diffeomorphism, the induced
density is the pushforward
\begin{equation}\label{eq:pushforward}
\rho(\cdot,t)=\x(\cdot,t)_{\#}\rho_0,
\end{equation}
and conservation of mass gives
\begin{equation}\label{eq:jacobian-density}
\rho(\x(\X,t),t)\,J(\X,t)=\rho_0(\X),
\qquad\text{or equivalently}\qquad
\rho(\x(\X,t),t)
=
\frac{\rho_0(\X)}{\det\Fdg(\X,t)}.
\end{equation}
Consequently,
\begin{equation}\label{eq:kinetic-lagrangian}
\int_{\R^d}
\frac{1}{2}|\vvec(\x,t)|^2\rho(\x,t)\,\dd\x
=
\int_{\R^d}
\frac{1}{2}|\partial_t\x(\X,t)|^2\rho_0(\X)\,\dd\X
=
\E_{\X\sim\rho_0}\!\left[\frac{1}{2}\bigl|\partial_t\x(\X,t)\bigr|^2\right].
\end{equation}
The integral over the current configuration is thus pulled back
to the reference domain, where the weight $\rho_0(\X)\,\dd\X$ depends neither
on time nor on the flow map. Throughout the paper,
$\E_{\X\sim\rho_0}[f(\X)]=\int_{\R^d}f(\X)\,\rho_0(\X)\,\dd\X$ denotes such an
integral over the reference domain, and the density-dependent costs are
written in the same form in Section~\ref{sec:variational}.
The Eulerian problem \eqref{eq:eulerian-mfg} can therefore be written as an
optimization over the flow map alone. We call
\begin{equation}\label{eq:lagrangian-action}
\cJ[\x]
:=
\int_0^T
\left[
\E_{\X\sim\rho_0}\!\left[\frac{1}{2}\bigl|\partial_t\x(\X,t)\bigr|^2\right]
+
\cF\bigl[\rho(\cdot,t)\bigr]
\right]\dd t
+
\cG\bigl[\rho(\cdot,T)\bigr],
\qquad
\rho(\cdot,t)=\x(\cdot,t)_{\#}\rho_0,
\end{equation}
the \emph{Lagrangian action}, and minimize it over sufficiently regular families of orientation-preserving diffeomorphisms subject to
\[
\x(\X,0)=\X,
\qquad
\det\nabla_{\X}\x(\X,t)>0.
\]
Conversely, a sufficiently regular family of invertible maps defines the
Eulerian velocity
\begin{equation}\label{eq:eulerian-velocity}
\vvec(\x,t)
=
\partial_t\x(\X,t),
\qquad
\X=\x(\cdot,t)^{-1}(\x),
\end{equation}
and the pair $(\rho,\vvec)$, with $\rho(\cdot,t)$ given by \eqref{eq:pushforward},
satisfies the continuity equation \eqref{eq:continuity}. The Eulerian and
Lagrangian formulations are thus equivalent in the classical regime in which
the characteristic flow remains regular and invertible.

The continuity equation holds identically for the pushforward
\eqref{eq:pushforward} of every admissible flow, while the initial condition
and global invertibility remain part of the admissible class. For
differentiable potentials, the action can be varied directly within this
class without a continuity-equation multiplier.

Let $\bm\eta(\X,t)$ be a smooth perturbation, compactly supported in
the Lagrangian coordinate $\X$ and satisfying $\bm\eta(\X,0)=0$, taken so that
$\x_\epsilon:=\x+\epsilon\bm\eta$ remains in the admissible diffeomorphic
class for sufficiently small $|\epsilon|$, and write
$\rho_\epsilon(\cdot,t)=\x_\epsilon(\cdot,t)_{\#}\rho_0$. For any test function $f$ the definition of
the pushforward gives
$\int f\,\dd\rho_\epsilon(\cdot,t)=\E_{\X\sim\rho_0}\bigl[f\bigl(\x(\X,t)+\epsilon\bm\eta(\X,t)\bigr)\bigr]$,
so differentiating at $\epsilon=0$ and taking
$f=\delta\cF/\delta\rho\bigl[\rho(\cdot,t)\bigr]$,
\begin{equation}\label{eq:pushforward-variation}
  \frac{\dd}{\dd\epsilon}\bigg|_{\epsilon=0}\cF\bigl[\rho_\epsilon(\cdot,t)\bigr]
  =
  \E_{\X\sim\rho_0}\!\left[
    \nabla\frac{\delta\cF}{\delta\rho}\bigl[\rho(\cdot,t)\bigr]\bigl(\x(\X,t)\bigr)
    \cdot\bm\eta(\X,t)
  \right].
\end{equation}
Thus a perturbation of the flow map changes the functional through the spatial gradient
of its first variation, evaluated at the agent's current position. The kinetic term needs only an
integration by parts in $t$, in which the boundary term at $t=0$ drops because
$\bm\eta(\cdot,0)=0$, and \eqref{eq:pushforward-variation} applies verbatim to $\cG$ at $t=T$.
Collecting the three contributions,
\begin{equation}\label{eq:action-variation}
  \begin{aligned}
    \frac{\dd}{\dd\epsilon}\bigg|_{\epsilon=0}\cJ[\x_\epsilon]
    &=
    \int_0^T
    \E_{\X\sim\rho_0}\!\left[
      \left(
        -\,\partial_t^2\x(\X,t)
        +
        \nabla\frac{\delta\cF}{\delta\rho}\bigl[\rho(\cdot,t)\bigr]\bigl(\x(\X,t)\bigr)
      \right)\cdot\bm\eta(\X,t)
    \right]\dd t
    \\[1mm]
    &\quad
    +
    \E_{\X\sim\rho_0}\!\left[
      \left(
        \partial_t\x(\X,T)
        +
        \nabla\frac{\delta\cG}{\delta\rho}\bigl[\rho(\cdot,T)\bigr]\bigl(\x(\X,T)\bigr)
      \right)\cdot\bm\eta(\X,T)
    \right].
  \end{aligned}
\end{equation}
Since $\bm\eta$ is arbitrary on $(0,T)$ and, the terminal state being free, also at $t=T$, a
stationary map satisfies, for $\rho_0$-almost every $\X$,
\begin{equation}\label{eq:lagrangian-optimality}
\begin{cases}
  \partial_t^2\x(\X,t)
  =
  \nabla\dfrac{\delta\cF}{\delta\rho}\bigl[\rho(\cdot,t)\bigr]\bigl(\x(\X,t)\bigr),
  & t\in(0,T),
  \\[2mm]
  \x(\X,0)=\X,
  \\[1mm]
  \partial_t\x(\X,T)
  =
  -\nabla\dfrac{\delta\cG}{\delta\rho}\bigl[\rho(\cdot,T)\bigr]\bigl(\x(\X,T)\bigr),
\end{cases}
\end{equation}
together with $\rho(\cdot,t)=\x(\cdot,t)_{\#}\rho_0$. For each fixed $\X$, \eqref{eq:lagrangian-optimality} is a second-order
two-point boundary value problem in time, with initial position $\X$ and a
terminal condition on the velocity determined by the terminal coupling.
The trajectories are coupled only through the density $\rho(\cdot,t)$,
which is determined by the flow map. The sign in the first line is worth noting: $\cF$ is a cost rather
than a mechanical potential, so it enters with the sign opposite to Newton's law, and it is the two
endpoint conditions that carry agents toward low-cost configurations.

System \eqref{eq:lagrangian-optimality} is \eqref{eq:mfg-system} read along characteristics.
Substituting $\vvec(\x(\X,t),t)=\partial_t\x(\X,t)$ makes the first line the material-derivative
form \eqref{eq:v-equation}, and the third the terminal condition of \eqref{eq:mfg-system} after
$\vvec=\nabla\phi$ and $\phi(\cdot,T)=-\delta\cG/\delta\rho\bigl[\rho(\cdot,T)\bigr]$. The multiplier has disappeared; the map equations remain indexed by
$\X$ and retain coupled initial and terminal conditions. The
linear--quadratic instance of Section~\ref{sec:lq-validation} is solved by exactly this route: for
$\cF$ and $\cG$ as in \eqref{eq:lq-cost}, \eqref{eq:lagrangian-optimality} becomes
$\varphi''=q\,\varphi$ with $\varphi'(1)=-q_T\varphi(1)$, whose solution is the affine exact map
\eqref{eq:lq-affine-map} used there as a pointwise reference.

\begin{remark}[Free flow]\label{rem:free-flow}
When $\cF\equiv0$, \eqref{eq:lagrangian-optimality} reduces to $\partial_t^2\x(\X,t)=0$: along each
trajectory the velocity $\partial_t\x(\X,t)$ is constant in time, and the flow map is affine in $t$,
\[
  \x(\X,t)=\X+t\,\bm u(\X),
  \qquad
  \bm u(\X)=-\nabla\frac{\delta\cG}{\delta\rho}\bigl[\rho(\cdot,T)\bigr]\bigl(\x(\X,T)\bigr).
\]
The whole flow is then carried by the single terminal map,
$\x(\cdot,t)=\bigl(1-\tfrac tT\bigr)\,\mathrm{id}+\tfrac tT\,\x(\cdot,T)$, and $t\mapsto\rho(\cdot,t)$
is the straight-line interpolation between $\rho_0$ and $\rho(\cdot,T)$: the trajectories are the straight
lines already noted after \eqref{eq:v-equation}. Along the trajectories that carry mass,
$\X=\x(\X,T)+T\nabla g\bigl(\x(\X,T)\bigr)$ with
$g=\frac{\delta\cG}{\delta\rho}[\rho(\cdot,T)]$. If $\rho_0$ is strictly positive
and the maps $\x(\cdot,t)$, $0\le t\le T$, are smooth diffeomorphisms of $\R^d$,
the terminal map therefore has a symmetric Jacobian, which is positive definite
because $(1-s)I+s\nabla\x(\cdot,T)$ is nonsingular for $s\in[0,1]$. The terminal
map is then the gradient of a convex function, and $t\mapsto\rho(\cdot,t)$ is the
displacement interpolation of \cite{mccann1997convexity}. The non-affine exact reference in
Section~\ref{sec:nonaffine-validation} uses this structure.
\end{remark}

\begin{remark}[Convexity and stationary flow maps]\label{rem:continuous-optimality}
Convexity of \eqref{eq:eulerian-mfg} in $(\rho,\bm m)$ does not in general
carry over to the Lagrangian action \eqref{eq:lagrangian-action}, since the
pushforward $\x(\cdot,t)_\#\rho_0$ depends nonlinearly on the flow map.
Conversely, a functional that is not convex in the density may be convex in
the flow map. The variance functional in \eqref{eq:lq-cost} is concave along
linear interpolations of densities, because the population mean is linear in
$\rho$, whereas in the flow map it is the convex quadratic
$\frac q2\,\E_{\X\sim\rho_0}\bigl|\x(\X,t)-\E_{\X'\sim\rho_0}\x(\X',t)\bigr|^2$.

Formally, however, the two formulations have the same stationary points, so
convexity in $(\rho,\bm m)$ still gives global optimality in the flow map.
For this formal argument we assume that $\rho_0$ is strictly positive
on $\R^d$, that the flow maps are smooth diffeomorphisms of $\R^d$, and that
all quantities are regular and integrable enough for the steps below. The
positivity matters, because \eqref{eq:lagrangian-optimality} constrains only
the trajectories that carry mass.
The passage from \eqref{eq:mfg-system} to \eqref{eq:lagrangian-optimality} was
shown above. Conversely, let $\x$ satisfy
\eqref{eq:lagrangian-optimality}, which by continuity and the positivity
of $\rho_0$ then holds for every $\X\in\R^d$.
Without assuming that it is a
gradient, the Eulerian velocity \eqref{eq:eulerian-velocity} satisfies
\[
  \partial_t\vvec+(\vvec\cdot\nabla)\vvec=\nabla\frac{\delta\cF}{\delta\rho}[\rho],
  \qquad
  \vvec(\cdot,T)=-\nabla\frac{\delta\cG}{\delta\rho}\bigl[\rho(\cdot,T)\bigr].
\]
Write $A=\nabla\vvec$, with $A_{ij}=\partial_jv_i$, and $\Omega=A-A^\top$.
Taking the spatial gradient of the first equation gives
$(\partial_t+\vvec\cdot\nabla)A+A^2=\nabla^2(\delta\cF/\delta\rho)$, and
subtracting the transpose,
\[
  (\partial_t+\vvec\cdot\nabla)\Omega=-A\Omega-\Omega A^\top.
\]
Along each trajectory this is a linear equation for $\Omega$, and the terminal
condition gives $\Omega(\cdot,T)=0$. Hence $\Omega\equiv0$ and $\vvec=\nabla\phi$,
and after a function of $t$ is added to $\phi$, the pair $(\rho,\phi)$ solves
\eqref{eq:mfg-system}. When $\cF$ and $\cG$ are convex, \eqref{eq:mfg-system} is
sufficient for global minimality in $(\rho,\bm m)$: for every admissible
pair $(\tilde\rho,\tilde\vvec)$ with the same initial density, convexity, the
continuity equation and the terminal condition show that the objective of
\eqref{eq:eulerian-mfg} at $(\tilde\rho,\tilde\vvec)$ exceeds its value at
$(\rho,\nabla\phi)$ by at least
$\frac12\int_0^T\!\int_{\R^d}\tilde\rho\,|\tilde\vvec-\nabla\phi|^2\dd\x\dd t$. By
\eqref{eq:kinetic-lagrangian}, every admissible flow map has the same cost as
its Eulerian pair, so the stationary flow map minimizes
\eqref{eq:lagrangian-action} over the admissible class, although the action is
not convex in $\x$.
\end{remark}

\section{Displacement parameterization of the flow map and the discrete variational principle}\label{sec:residual}

The optimality equation \eqref{eq:lagrangian-optimality} is second order in time,
with conditions at opposite ends of the horizon: the position is prescribed at
$t=0$, while the condition at $t=T$ involves the velocity $\partial_t\x$.
Direct forward integration would require the unknown initial velocity; backward
integration would require the unknown terminal position. The equation is also
nonlinear in the flow map and nonlocal in $\X$. Its right-hand side is the gradient of a
first variation evaluated at the unknown position and at the density
$\rho(\cdot,t)=\x(\cdot,t)_{\#}\rho_0$ generated by the map.
Moreover the gradient in \eqref{eq:lagrangian-optimality} is an \emph{Eulerian} one: it is taken
in the spatial variable and evaluated at $\x(\X,t)$. Writing
\eqref{eq:lagrangian-optimality} as an equation for the map alone therefore means carrying out the
substitutions
\begin{equation}\label{eq:eulerian-to-label}
  \nabla = \Fdg^{-\top}\nabla_{\X},
  \qquad
  \rho\bigl(\x(\X,t),t\bigr) = \frac{\rho_0(\X)}{\det\Fdg(\X,t)},
  \qquad
  \Fdg(\X,t)=\nabla_{\X}\x(\X,t),
\end{equation}
which express the optimality equation in the Lagrangian coordinate $\X$. For the entropy
$\cF[\rho]=\beta\int\rho\log\rho\,\dd\x$ of Section~\ref{sec:entropic-validation}, whose first
variation is $\beta(\log\rho+1)$, equation \eqref{eq:lagrangian-optimality} reads
\begin{equation}\label{eq:entropy-map-equation}
  \partial_t^2\x(\X,t)
  =
  \beta\,\Fdg^{-\top}\nabla_{\X}
  \Bigl[\log\rho_0(\X)-\log\det\Fdg(\X,t)\Bigr],
\end{equation}
a quasilinear second-order equation in $(\X,t)$ whose coefficient is the inverse deformation
gradient and whose source differentiates the log-determinant of the unknown map's own Jacobian.
Admissibility additionally requires $\x(\cdot,t)$ to be a diffeomorphism
at every $t$, a condition that \eqref{eq:lagrangian-optimality} alone
does not enforce.

Instead of solving the boundary value problem
\eqref{eq:lagrangian-optimality} directly, we discretize the action \eqref{eq:lagrangian-action} and minimize the resulting
finite-dimensional objective, evaluating the nonlocal terms by sampling.
The terminal cost enters the objective directly, so its associated velocity
condition follows from stationarity. Section~\ref{sec:geometry} gives a
sufficient step-size condition for invertibility and describes the penalties
used during training.

Section~\ref{sec:residual-param} introduces the displacement
parameterization and the Jacobian recursion that carries the density along
the flow. Section~\ref{sec:variational} assembles the discrete action and
writes each of its terms as an integral over the reference domain.

\subsection{Displacement parameterization and kinematics}\label{sec:residual-param}

We discretize time by $t_n = n\tau$, $n=0,\dots,N$, with $\tau = T/N$. Instead of directly parameterizing a large deformation $\x(\cdot,t_n)$, we write the map incrementally:
\begin{equation}\label{eq:residual-dynamics}
  \x^{n+1}(\X) = \Psi^n\bigl(\x^n(\X)\bigr),
  \qquad
  \Psi^n(\x) = \x + \tau \Uvec_\theta^n(\x),
  \qquad
  \x^0(\X)=\X.
\end{equation}
Each incremental map $\Psi^n$ is the identity plus a displacement. Here $\Uvec_\theta^n:\R^d\to \R^d$ is a trainable displacement field, evaluated at the current position. Since it enters \eqref{eq:residual-dynamics} with the factor $\tau$, it has the units of a velocity. It may be implemented either by separate networks for each time step or by a single network with time input. We refer to \eqref{eq:residual-dynamics} as the displacement parameterization of the flow map.

The recursion \eqref{eq:residual-dynamics} is the forward Euler
discretization of the flow-map equation \eqref{eq:flow-map}, with
$\Uvec_\theta^n$ in the role of the Eulerian velocity $\vvec(\cdot,t_n)$.
The unknowns of the discrete problem are therefore $N$ fields of the current
position, whereas the quantities that enter the action are carried along the
trajectories that start from the reference domain. Two properties of this
parameterization are used below. First, no single map far from the identity
has to be represented: the deformation $\X\mapsto\x^n(\X)$ accumulates
through $n$ incremental maps, each of which displaces a point by
$\tau\Uvec_\theta^n$. Second, invertibility can be controlled one step at a
time, since a bound on $\tau\nabla\Uvec_\theta^n$ makes $\Psi^n$ a
diffeomorphism and compositions of diffeomorphisms are diffeomorphisms
(Section~\ref{sec:positivity}); maps of this form, with a contractive
displacement, are also the layers of invertible residual networks
\cite{behrmann2019invertible}.

To evaluate density-dependent costs along the discrete flow, we
propagate the deformation gradient together with the positions.
By the chain rule applied to \eqref{eq:residual-dynamics}, the
deformation gradient $\Fdg^n(\X):=\nabla_{\X}\x^n(\X)$ satisfies
\begin{equation}\label{eq:F-recursion}
  \Fdg^{n+1}(\X)
  =
  \bigl(I + \tau \nabla \Uvec_\theta^n(\x^n(\X))\bigr)\,\Fdg^n(\X),
  \qquad \Fdg^0(\X)=I.
\end{equation}
Each step multiplies $\Fdg^n$ on the left by the gradient of the
incremental map, evaluated at the current position, so that $\Fdg^n$ is the
ordered product of the $n$ incremental deformation gradients. Taking the
determinant and then the logarithm, and writing $J^n:=\det\Fdg^n$, we obtain
the additive recursion
\begin{equation}\label{eq:logJ-recursion}
  \log J^{n+1}(\X)
  =
  \log J^n(\X)
  +
  \log\det\!\bigl(I+\tau \nabla \Uvec_\theta^n(\x^n(\X))\bigr),
  \qquad J^0(\X)=1,
\end{equation}
which is accumulated in the forward pass. By
\eqref{eq:jacobian-density}, the density at the transported positions is
then
\begin{equation}\label{eq:density-discrete}
  \rho^n(\x^n(\X))
  =
  \frac{\rho_0(\X)}{\det \Fdg^n(\X)}
  =
  \rho_0(\X)\,e^{-\log J^n(\X)}.
\end{equation}

The recursion \eqref{eq:logJ-recursion} is a discrete form of the
continuity equation. For small $\tau$,
$\log\det(I+\tau\nabla\Uvec)=\tau\tr(\nabla\Uvec)+O(\tau^2)=\tau\diver\Uvec+O(\tau^2)$,
so \eqref{eq:logJ-recursion} is consistent with the identity
$\frac{\dd}{\dd t}\log\det\nabla_{\X}\x(\X,t)=\diver\vvec(\x(\X,t),t)$, which
together with \eqref{eq:jacobian-density} is the continuity equation
\eqref{eq:continuity} written along trajectories. We keep the full
determinant instead of its linearization. Then \eqref{eq:density-discrete}
is exactly the density of the pushforward $(\x^n)_{\#}\rho_0$ whenever $\x^n$
is an orientation-preserving diffeomorphism, so that mass is conserved at
the discrete level and the time discretization affects the density only
through the map. The price is the $d\times d$ matrix
$\nabla\Uvec_\theta^n$ at every sample and every step: for a batch of $M$
samples, storing the Jacobians costs $O(MNd^2)$, and
Appendix~\ref{app:computational-cost} reports the measured cost of exact
determinants as $d$ increases.

\subsection{The discrete action on the reference domain}\label{sec:variational}

In a single forward pass, we compute the particle positions and their
Jacobians as functions of the parameters $\theta$, accumulating the log-Jacobian
by \eqref{eq:logJ-recursion}. We use these quantities to discretize the
Lagrangian action \eqref{eq:lagrangian-action}.
For the potential case, the discrete action associated with \eqref{eq:lagrangian-action} is
\begin{equation}\label{eq:discrete-action}
  \cJ_\tau(\theta)
  =
  \sum_{n=0}^{N-1}
  \E_{\X\sim\rho_0}\left[
    \frac{1}{2\tau}\,|\x^{n+1}(\X)-\x^n(\X)|^2
  \right]
  +
  \tau \sum_{n=0}^{N-1} \cF[\rho^n_\theta]
  +
  \cG[\rho^N_\theta],
\end{equation}
where $\x^n$ is generated by \eqref{eq:residual-dynamics}, and $\rho^n_\theta$ denotes the corresponding pushforward density.
By \eqref{eq:residual-dynamics}, the kinetic integrand equals
$\frac{\tau}{2}|\Uvec_\theta^n(\x^n(\X))|^2$, so the first sum is
$\tau\sum_{n}\E_{\X\sim\rho_0}\bigl[\frac12|\Uvec_\theta^n(\x^n(\X))|^2\bigr]$,
the discrete counterpart of the kinetic energy
\eqref{eq:kinetic-lagrangian}.

The three terms of \eqref{eq:discrete-action} correspond to three
choices in the time discretization. The kinetic term is exact for the
discrete path: if consecutive node positions are joined by straight
segments, $\x(\X,t)=\x^n(\X)+(t-t_n)\,\Uvec_\theta^n(\x^n(\X))$ for
$t\in[t_n,t_{n+1}]$, the kinetic part of \eqref{eq:lagrangian-action} equals
the first sum in \eqref{eq:discrete-action}. These segments are the partial
steps $\x\mapsto\x+s\tau\Uvec_\theta^n(\x)$, $s\in[0,1]$, which
Proposition~\ref{prop:positivity} shows to be diffeomorphisms under its
step-size condition. The running cost is integrated by the left-endpoint
rule on the time grid, so that the term at node $n$ involves only the maps
up to $\x^n$, and the terminal cost is evaluated at the last node. For a
smooth path sampled at the time nodes, the discrete action therefore differs
from \eqref{eq:lagrangian-action} by $O(\tau)$, the error of the
left-endpoint rule.

The kinetic term is already an integral over the reference domain,
whereas the running and terminal costs are defined through the density on
the current configuration.
To evaluate the terms $\cF[\rho^n_\theta]$ and
$\cG[\rho^N_\theta]$ in \eqref{eq:discrete-action}, we write the entropy, interaction energy, and terminal KL used in
Section~\ref{sec:validation} as integrals over the reference domain, that is, expectations over $\X\sim\rho_0$. The entropy
and terminal KL use the accumulated log-Jacobian; the interaction energy
uses pairs of particle positions.

\emph{Entropy.} For $\cF[\rho] = \beta\int \rho\log\rho$, the change of variables \eqref{eq:density-discrete} pulls the integral over the current configuration back to the reference domain,
\begin{equation}\label{eq:entropy-lagrangian}
  \cF[\rho^n_\theta]
  =
  \beta\,\E_{\X\sim\rho_0}\bigl[\log \rho_0(\X) - \log J^n(\X)\bigr],
\end{equation}
so the entropy is a function of the Jacobian recursion \eqref{eq:logJ-recursion} alone and its gradient flows back through every preceding step.
No density is reconstructed from the samples, and $\log J^n$ is
not differentiated with respect to $\X$. This is the main difference from
the optimality system: for the same functional, the map equation
\eqref{eq:entropy-map-equation} contains $\nabla_{\X}\log\det\Fdg$, whereas
the discrete action contains only the values of $\log J^n$ at the sampled
initial positions.

\emph{Interaction energy.} For an even kernel $W$, a pairwise interaction functional
\begin{equation}\label{eq:interaction-example}
  \cF[\rho]
  =
  \frac12 \iint_{\R^d\times\R^d} W(\x-\bm y)\,\rho(\x)\rho(\bm y)\,\dd\x\dd\bm y,
  \qquad
  \frac{\delta \cF}{\delta \rho} = W * \rho,
\end{equation}
can be evaluated as a double integral over the reference domain, without evaluating
the density explicitly:
\begin{equation}\label{eq:interaction-lagrangian}
  \cF[\rho^n_\theta]
  =
  \frac12\,\E_{\X,\X'\sim\rho_0}
  \bigl[W\bigl(\x^n(\X)-\x^n(\X')\bigr)\bigr],
\end{equation}
where $\X$ and $\X'$ are independent. This form involves the
transported positions only; the Jacobian does not enter.
With independent, identically distributed samples, the off-diagonal
$U$-statistic is unbiased for \eqref{eq:interaction-example}; the
two-dimensional Gaussian experiments instead use the source-pair estimator
of Section~\ref{sec:gaussian-training}, with freshly randomized Sobol rules.

\emph{Terminal matching.} A soft terminal penalty against a target $\rho_{\mathrm{tar}}$,
\begin{equation}\label{eq:terminal-kl}
  \cG[\rho^N_\theta]
  =
  \lambda_{\mathrm{KL}}\,\mathrm{KL}\bigl(\rho^N_\theta \,\|\, \rho_{\mathrm{tar}}\bigr)
  =
  \lambda_{\mathrm{KL}}\,\E_{\X\sim\rho_0}
  \bigl[\log\rho_0(\X) - \log J^N(\X) - \log\rho_{\mathrm{tar}}(\x^N(\X))\bigr],
\end{equation}
can be evaluated from the transported positions and accumulated
log-Jacobian.
The first two terms in the bracket are the log-density of
$\rho^N_\theta$ at $\x^N(\X)$ given by \eqref{eq:density-discrete}, and the
last term requires only pointwise values of the target density.

In summary, the discrete problem is to minimize $\cJ_\tau(\theta)$
over the parameters of the displacement fields. Every term is a single or
double integral over the reference domain of quantities produced by the
forward recursions \eqref{eq:residual-dynamics} and
\eqref{eq:logJ-recursion}, so it can be estimated by sampling
$\X\sim\rho_0$ and differentiated with respect to $\theta$ through the
recursions. The approximation has three sources: the time step $\tau$, the
sampling of the reference domain, and the class of displacement fields that
the network represents. The requirement that the maps $\x^n$ be
orientation-preserving diffeomorphisms, on which
\eqref{eq:density-discrete} rests, is the subject of
Section~\ref{sec:geometry}.

\begin{remark}[Optimality of stationary discrete flow maps]\label{rem:discrete-optimality}
Minimizing \eqref{eq:discrete-action} over the network parameters is not a
convex problem, but the unrestricted discrete problem inherits the convexity of
a problem in the densities. Regard \eqref{eq:discrete-action} as a functional
$\cJ_\tau(\x)$ of the node maps $\x=(\x^0,\dots,\x^N)$ with
$\x^0=\mathrm{id}$, and let $\x$ be stationary with respect to variations of
$\x^1,\dots,\x^N$. Assume that $\rho_0$ is strictly positive on $\R^d$,
that $\cF$ and $\cG$ are convex in the density, that
the node maps are smooth diffeomorphisms of $\R^d$, and that the within-step
interpolants $(1-s)\x^n+s\x^{n+1}$, $s\in[0,1]$, have nonsingular Jacobians.
Write $\Psi^n=\x^{n+1}\circ(\x^n)^{-1}$ for the incremental maps of
\eqref{eq:residual-dynamics}, and
\[
  f_n=\frac{\delta\cF}{\delta\rho}[\rho^n],
  \qquad
  g=\frac{\delta\cG}{\delta\rho}[\rho^N].
\]
Assume also that $f_n$ and $g$ are smooth, and that the potentials
introduced below are integrable against the competing densities; bi-Lipschitz
increments and first variations of at most quadratic growth suffice.
By \eqref{eq:pushforward-variation}, stationarity with respect to $\x^N$ and to
$\x^n$, $1\le n\le N-1$, gives, first along the trajectories and then
everywhere by continuity and the positivity of $\rho_0$,
\[
  (\Psi^{N-1})^{-1}(\bm y)=\bm y+\tau\nabla g(\bm y),
  \qquad
  (\Psi^{n-1})^{-1}(\bm y)=2\bm y-\Psi^n(\bm y)+\tau^2\nabla f_n(\bm y),
  \qquad \bm y\in\R^d.
\]
The first identity shows that $\nabla\Psi^{N-1}$ is symmetric, and the second
passes symmetry from $\nabla\Psi^n$ to $\nabla\Psi^{n-1}$, so each $\Psi^n$ is
a gradient, $\Psi^n=\nabla u_n$. The Jacobian of the interpolant is
$\bigl((1-s)I+s\nabla\Psi^n\bigr)\nabla\x^n$. If $\nabla\Psi^n(\bm y)$ had an
eigenvalue $\lambda\le0$, this Jacobian would be singular at
$s=1/(1-\lambda)\in(0,1]$. Hence $\nabla^2u_n\succ0$, and $\Psi^n$, the
gradient of a strictly convex function, is the optimal transport map from
$\rho^n$ to $\rho^{n+1}$ \cite{brenier1991polar}. A positive
determinant alone would not give this conclusion, since a symmetric Jacobian
with two negative eigenvalues has a positive determinant.

For any measurable maps $\bm y^n$ with $\bm y^0=\mathrm{id}$ and finite action,
$(\bm y^n,\bm y^{n+1})_\#\rho_0$ is a coupling of consecutive pushforwards, so
$\cJ_\tau(\bm y)\ge\mathcal E_\tau\bigl[\{(\bm y^n)_\#\rho_0\}\bigr]$, where
\[
  \mathcal E_\tau[\{\rho^n\}]
  =\sum_{n=0}^{N-1}\frac{W_2^2(\rho^n,\rho^{n+1})}{2\tau}
  +\tau\sum_{n=0}^{N-1}\cF[\rho^n]+\cG[\rho^N].
\]
Equality holds when every increment is an optimal transport map, as at the
stationary point. Since $W_2^2$ is jointly convex in its two arguments
\cite{villani2003topics}, $\mathcal E_\tau$ is convex along linear
interpolations of densities with $\rho^0=\rho_0$. The functions
\[
  a_n(\bm y)=\frac{|\bm y|^2/2-u_n(\bm y)}{\tau},
  \qquad
  b_{n+1}(\bm y)=\frac{|\bm y|^2/2-u_n^*(\bm y)}{\tau}
\]
are Kantorovich potentials for the cost $|\bm y-\bm z|^2/(2\tau)$ between
$\rho^n$ and $\rho^{n+1}$: by the Fenchel--Young inequality,
$a_n(\bm y)+b_{n+1}(\bm z)\le|\bm y-\bm z|^2/(2\tau)$, with equality on the
graph of $\Psi^n$. Because $\nabla a_n(\bm y)=(\bm y-\Psi^n(\bm y))/\tau$ and
$\nabla b_n(\bm y)=(\bm y-(\Psi^{n-1})^{-1}(\bm y))/\tau$, the stationarity
equations say that $b_n+a_n+\tau f_n$, $1\le n\le N-1$, and $b_N+g$ are
constant. For any competitor $\{\rho'^n\}$ with $\rho'^0=\rho_0$, the bound
$W_2^2(\mu,\nu)/(2\tau)\ge\int a_n\dd\mu+\int b_{n+1}\dd\nu$, its equality at
$(\rho^n,\rho^{n+1})$, and the convexity of $\cF$ and $\cG$, in the form
$\cF[\rho'^n]-\cF[\rho^n]\ge\int f_n\dd(\rho'^n-\rho^n)$ and its analogue for
$\cG$, give
\[
  \mathcal E_\tau[\{\rho'^n\}]-\mathcal E_\tau[\{\rho^n\}]
  \ge\sum_{n=1}^{N-1}\int(b_n+a_n+\tau f_n)\dd(\rho'^n-\rho^n)
  +\int(b_N+g)\dd(\rho'^N-\rho^N)=0.
\]
Therefore $\cJ_\tau(\bm y)\ge\mathcal E_\tau[\{\rho^n\}]=\cJ_\tau(\x)$ for
every sequence of maps: the stationary node maps are a global minimizer of
$\cJ_\tau$. This minimizer is unique. If
$\cJ_\tau(\bm y)=\cJ_\tau(\x)$, then the Fenchel--Young inequality holds with
equality at $(\bm y^n(\X),\bm y^{n+1}(\X))$ for $\rho_0$-almost every $\X$
and every $n$. Equality occurs only on the graph of $\Psi^n=\nabla u_n$, so
$\bm y^{n+1}=\Psi^n(\bm y^n)$, and $\bm y^n=\x^n$ $\rho_0$-almost everywhere by
induction from $\bm y^0=\mathrm{id}$.

The within-step condition holds whenever $\tau L<1$, by
Proposition~\ref{prop:positivity}. Up to additive constants, $-b_n$ satisfies
the dynamic programming recursion
$-b_n(\bm y)=\tau f_n(\bm y)+\inf_{\bm z}\bigl\{|\bm y-\bm z|^2/(2\tau)-b_{n+1}(\bm z)\bigr\}$,
with $-b_N=g$ and the infimum attained at $\bm z=\Psi^n(\bm y)$. Thus $-b_n$ is
a discrete value function: $b_n$ plays the role of $\phi(\cdot,t_n)$,
and the identity
$\Uvec^n(\bm y)=(\Psi^n(\bm y)-\bm y)/\tau=\nabla b_{n+1}\bigl(\Psi^n(\bm y)\bigr)$
for the displacement field is the discrete counterpart of $\vvec=\nabla\phi$ in
Remark~\ref{rem:continuous-optimality}.

The hypotheses above are natural for Gaussian initial data and smooth
invertible maps. Compactly
supported densities and hard density constraints require separate treatment,
and the corridor problem of Section~\ref{sec:corridor}, whose penalty is not
twice differentiable and is also applied at the terminal node, is not covered.
\end{remark}

\section{Geometric regularity and the training objective}\label{sec:geometry}

The density formula \eqref{eq:density-discrete} requires an invertible,
orientation-preserving map. Section~\ref{sec:positivity} gives a sufficient
step-size condition. Section~\ref{sec:barriers} describes the training
penalties and their relation to this condition,
Section~\ref{sec:algorithm} states the algorithm, and
Section~\ref{sec:gaussian-training} gives the estimator used for Gaussian
source and target distributions.

\subsection{Positivity of the Jacobian}\label{sec:positivity}

The density formula \eqref{eq:jacobian-density} requires $\det \Fdg^n(\X)>0$. With the displacement parameterization \eqref{eq:residual-dynamics}, each step satisfies
\[
  \Fdg^{n+1} = (I+\tau \nabla \Uvec_\theta^n)\,\Fdg^n.
\]
The following step-size condition bounds the smallest singular value of each
factor away from zero.

\begin{proposition}\label{prop:positivity}
Suppose the displacement fields $\Uvec_\theta^n$ are $C^1(\R^d)$ and
there is $L$ with $\tau L<1$ such that $\tau\|\nabla \Uvec_\theta^n(\x^n(\X))\|_2 \le \tau L$ for every $\X$ and every $n=0,\dots,N-1$. Then each incremental map satisfies
\[
  \det\bigl(I+\tau \nabla \Uvec_\theta^n(\x^n(\X))\bigr) > 0,
  \qquad
  \sigma_{\min}\bigl(I+\tau \nabla \Uvec_\theta^n(\x^n(\X))\bigr) \;\ge\; 1-\tau L,
\]
and consequently
\[
  \det \Fdg^n(\X) > 0,
  \qquad
  \sigma_{\min}\bigl(\Fdg^n(\X)\bigr) \;\ge\; (1-\tau L)^n
  \qquad\text{for all } \X,\ n.
\]
Every partial step $\x\mapsto\x+s\tau\Uvec_\theta^n(\x)$,
$s\in[0,1]$, is a global orientation-preserving $C^1$ diffeomorphism.
Thus \eqref{eq:jacobian-density} is well defined at every node and
throughout the interpolated trajectory.
\end{proposition}

\begin{proof}
Fix $\X,n$ and set $A_s = I + s\,\tau\nabla \Uvec_\theta^n(\x^n(\X))$ for $s\in[0,1]$. For every $s\in[0,1]$ we have $\|s\,\tau\nabla \Uvec_\theta^n\|_2 \le \tau L < 1$, hence $\sigma_{\min}(A_s)\ge 1-\tau L>0$ and $A_s$ is invertible. Therefore $s\mapsto \det A_s$ is continuous and nowhere zero on $[0,1]$; since $\det A_0 = 1 > 0$, it follows that $\det A_1>0$. The statements for $\Fdg^n = A_1^{(n-1)}\cdots A_1^{(0)}$ follow from multiplicativity of the determinant and from $\sigma_{\min}(BC)\ge\sigma_{\min}(B)\,\sigma_{\min}(C)$.
Starting from $\x^0=\mathrm{id}$, we argue inductively that $\x^n$ is
onto. The assumed derivative bound then holds for $\Uvec_\theta^n$ at
every spatial point. For any target $\bm y$ and $s\in[0,1]$, the inverse
equation $\bm z=\bm y-s\tau\Uvec_\theta^n(\bm z)$ is a contraction
with constant at most $\tau L<1$, so it has a unique solution on $\R^d$.
The nonsingular derivative gives a $C^1$ inverse. Composition establishes
global invertibility at every node and throughout each partial step;
the determinant argument above establishes positive orientation.
\end{proof}

The within-step invertibility in Proposition~\ref{prop:positivity} also
has a variational meaning. By Remark~\ref{rem:discrete-optimality}, when $\cF$
and $\cG$ are convex, a stationary point of the unrestricted discrete action
whose incremental maps satisfy it is a global minimizer, and every such
increment is an optimal transport map between consecutive densities.

\subsection{Barrier surrogates and the training objective}\label{sec:barriers}

Proposition~\ref{prop:positivity} gives a global contraction condition
and a lower bound on the smallest singular value of the Jacobian of each incremental map. This condition is sufficient but not necessary, and we do not impose it on the networks during training. During training, we use soft penalties to discourage loss of positivity. After training, we check the determinants on the evaluation particles as described in Section~\ref{sec:validation}. The training objective includes the determinant barrier
\begin{equation}\label{eq:det-barrier}
  \cR_{\det}(\theta)
  =
  \sum_{n=0}^{N-1}
  \E_{\X\sim\rho_0}
  \left[
    \psi\Bigl(\det(I+\tau \nabla \Uvec_\theta^n(\x^n(\X)))\Bigr)
  \right],
\end{equation}
where $\psi$ penalizes small or nonpositive determinants; the instantiation used in the experiments is specified in Section~\ref{sec:validation}.

The absolute determinant is the product of the singular values. Expansion in
some directions can compensate for contraction in another, so the determinant
barrier \eqref{eq:det-barrier} need not prevent
$\sigma_{\min}(I+\tau\nabla \Uvec_\theta^n)\to0$.
A more direct penalty on local near-singularity is
\begin{equation}\label{eq:spec-barrier}
  \cR_{\mathrm{spec}}(\theta)
  =
  \sum_{n=0}^{N-1}
  \E_{\X\sim\rho_0}
  \left[
    \psi\Bigl(\sigma_{\min}\bigl(I+\tau \nabla \Uvec_\theta^n(\x^n(\X))\bigr)\Bigr)
  \right],
\end{equation}
which does not, however, enforce
the contraction hypothesis $\tau L<1$ or determine orientation.

The final training objective in the potential case is
\begin{equation}\label{eq:full-loss-potential}
  \cL_\tau(\theta)
  =
  \cJ_\tau(\theta)
  +
  \lambda_{\det}\cR_{\det}(\theta)
  +
  \lambda_{\mathrm{reg}}\cR_{\mathrm{reg}}(\theta),
\end{equation}
where $\cR_{\mathrm{reg}}$ may control $\|\nabla \Uvec_\theta^n\|$ or enforce other smoothness constraints.

\subsection{Training algorithm}\label{sec:algorithm}

At each training iteration, we propagate sampled particles and their Jacobians
through the time grid using the parameterization and the
Jacobian recursion of Section~\ref{sec:residual-param}. We then update the network parameters
using the gradient of a sampled version of the objective
\eqref{eq:full-loss-potential}.

The inputs are the initial distribution, the running and terminal functionals,
a time grid, a network architecture, a random seed and an optimization budget.
A complete run includes initialization and the sampling schedule:
\begin{enumerate}[label=\arabic*.]
  \item Initialize $\theta$ randomly with a small final-layer scale, giving a
  flow close to the identity.
  \item At each optimization update, draw fresh samples $\X_i \sim \rho_0$,
  $i=1,\dots,M$; for a pair-interaction estimator, draw fresh source pairs.
  Initialize $\x_i^0=\X_i$ and $\Fdg_i^0=I$.
  \item For $n=0,\dots,N-1$, update
  \[
    \x_i^{n+1} = \x_i^n + \tau \Uvec_\theta^n(\x_i^n),
  \]
  and
  \[
    \Fdg_i^{n+1} = \bigl(I+\tau \nabla \Uvec_\theta^n(\x_i^n)\bigr)\Fdg_i^n.
  \]
  \item Under the injectivity assumptions, compute $\rho_\theta^n$ using
  \[
    \rho_\theta^n(\x_i^n) = \frac{\rho_0(\X_i)}{\det \Fdg_i^n}.
  \]
  \item Form a sampled version of \eqref{eq:full-loss-potential}, differentiate
  through the rollout and Jacobian recursion, and update $\theta$ with the
  chosen optimizer. Repeat with fresh samples until the optimization
  budget is spent.
  \item Evaluate the objective of the final iterate on independent
  samples, and check separately that every sampled per-step determinant is
  positive.
\end{enumerate}

\subsection{Training with Gaussian source and target distributions}\label{sec:gaussian-training}

The nonlocal problem of Section~\ref{sec:nonlocal-2d} has a
standard Gaussian source and a Gaussian terminal target. This subsection
records the form of the terminal KL estimator used to train it.
For a standard Gaussian source and terminal target
$\mathcal N(\bm m,\Sigma)$, we rewrite the terminal KL estimator using
Gaussian integration by parts. Let $\Lambda=\Sigma^{1/2}$ be the symmetric positive square root,
$\bm y(\X)=\x_\theta^N(\X)$, $\Fdg(\X)=\nabla_{\X}\bm y(\X)$ and
$\bm e(\X)=\bm y(\X)-\bm m-\Lambda\X$. The raw terminal KL integrand satisfies
\begin{equation}\label{eq:gaussian-kl-expanded}
  \ell_{\rm raw}(\X)
  =\frac12 \bm e(\X)^\top\Sigma^{-1}\bm e(\X)
    +\X^\top\Lambda^{-1}\bm e(\X)-\log\det \Fdg(\X)+\log\det \Lambda.
\end{equation}
Gaussian integration by parts gives
$\E[\X^\top\Lambda^{-1}\bm e(\X)]=\E[\tr(\Lambda^{-1}\Fdg(\X))-d]$.
Consequently the estimator
\begin{equation}\label{eq:gaussian-kl-stein}
  \ell_{\rm St}(\X)
  =\frac12 \bm e(\X)^\top\Sigma^{-1}\bm e(\X)
    +\tr(\Lambda^{-1}\Fdg(\X))-d-\log\det \Fdg(\X)+\log\det \Lambda
\end{equation}
has the same expectation as \eqref{eq:gaussian-kl-expanded}, subject to the
density-map assumptions and the usual integration-by-parts integrability
conditions. Finite compositions of incremental maps with tanh displacement networks have
bounded displacements and derivatives, which provides the required
integrability. The estimator \eqref{eq:gaussian-kl-stein} uses only the
terminal positions and deformation gradients, which the forward rollout
already computes. Its integrand also fluctuates less near the map
$\X\mapsto\bm m+\Lambda\X$: if $\bm e=\epsilon\bm h$, then
$\ell_{\rm St}=O(\epsilon^2)$ pointwise, whereas $\ell_{\rm raw}$ contains
the first-order term
$\epsilon\,[\X^\top\Lambda^{-1}\bm h-\tr(\Lambda^{-1}\nabla\bm h)]$, which has
mean zero but does not vanish pointwise. The identity is
specific to the stated Gaussian source and target; the integrand need not
be pointwise nonnegative for a nonsymmetric $\Fdg$.

For the nonlocal kernel $W$, a batch of $M$ source pairs $(\X_i,\X_i')$ gives
the training estimator
\begin{equation}\label{eq:paired-gaussian-objective}
  \widehat{\cJ}_\tau
  =\frac1M\sum_{i=1}^M
  \left\{\frac{k_\theta(\X_i)+k_\theta(\X_i')}2
  +\lambda_{\rm KL}\frac{\ell_{\rm St}(\X_i)+\ell_{\rm St}(\X_i')}2
  +\frac{\lambda_W\tau}{2}\sum_{n=0}^{N-1}
  W\bigl(\x_\theta^n(\X_i)-\x_\theta^n(\X_i')\bigr)\right\},
\end{equation}
where $k_\theta(\X)=\frac\tau2\sum_n|\Uvec_\theta^n(\x_\theta^n(\X))|^2$.
The two points $\X_i$ and $\X_i'$ of a source pair are independent in the defining expectation.
At each update, the source pairs are drawn from a freshly scrambled
Sobol sequence in $2d$ dimensions and mapped to Gaussian samples by the
inverse normal distribution function (Appendix~\ref{app:training-protocol}).

In Section~\ref{sec:nonlocal-2d}, we train with this estimator from random
initialization, with the full interaction active from the first update; the
schedule is given in Appendix~\ref{app:training-protocol}.
Independent evaluation uses the raw terminal KL integrand
\eqref{eq:gaussian-kl-expanded}.

\section{Numerical studies}\label{sec:validation}

In this section, we study several aspects of the flow-map
discretization through numerical examples. We first consider
problems with exact affine and non-affine flow maps to
examine the accuracy of the computed maps and the density
evaluation through the deformation gradient (Section~5.1).
We then consider mean-field games with Gaussian-kernel
repulsion, for which the optimal discrete evolution cannot
be restricted to the Gaussian family (Section~5.2).
Further examples include a coupled nonlocal problem in
ten dimensions (Section~5.3) and a crowd motion problem
with penalized density constraints (Section~5.4).

We use a single network across all time steps, with position and time as inputs and the displacement field $\Uvec_\theta^n$ as
the output. Unless stated otherwise, we use width $128$, depth $3$, $N=16$ time steps, and
$M=2048$ training samples per iteration.

The determinant barrier \eqref{eq:det-barrier} uses the quadratic hinge
$\psi(s)=[\,0.03-s\,]_+^2$. In the corridor problem of
Section~\ref{sec:corridor}, we sum the per-particle hinge penalties over the
training batch. For determinants below $\delta=10^{-2}$, we replace the logarithm in the density terms
by its tangent line at $\delta$. For each trained flow, we compute the exact determinant of the step Jacobian at every time step for every evaluation particle. We report quantities based on the map density only if all these determinants are positive.

\subsection{Problems with exact reference solutions}\label{sec:gates}

We first consider problems with exact flow maps to assess how accurately the proposed method approximates the flow map.

\subsubsection{A canonical linear--quadratic MFG}\label{sec:lq-validation}

\begin{figure}[!htbp]
  \centering
  \includegraphics[width=\textwidth]{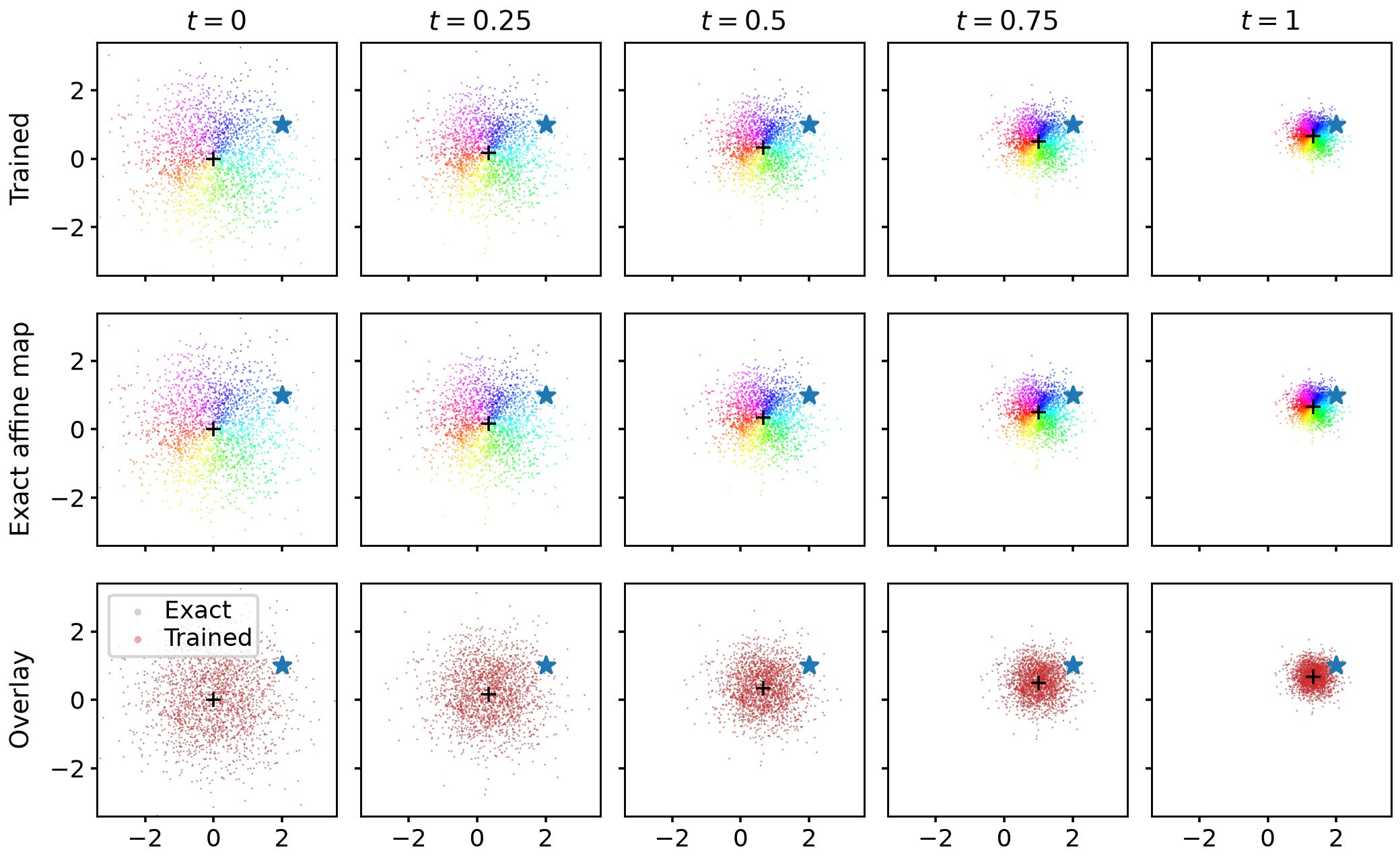}
  \caption{Canonical linear--quadratic problem: trained and exact particle clouds from the same initial samples. The blue star marks $\bm c=(2,1)$. The terminal cost favors endpoints near $\bm c$, and the equilibrium mean ends at $\tfrac23\bm c$.}
  \label{fig:lq-snapshots}
\end{figure}

Consider the canonical linear--quadratic MFG: the instance of \eqref{eq:lagrangian-action} on the horizon $T=1$ with
\begin{equation}\label{eq:lq-cost}
  \cF[\rho]=\frac{q}{2}\int\bigl|\x-\bm m(\rho)\bigr|^2\dd\rho(\x),
  \qquad
  \cG[\rho]=\frac{q_T}{2}\int|\x-\bm c|^2\dd\rho(\x),
\end{equation}
where $\bm m(\rho)=\int \x\,\dd\rho(\x)$ is the population mean, so an agent that is at $\x$ at time $t$ and moves with velocity $\vvec$ pays the running cost $\tfrac12|\vvec|^2+\tfrac{q}{2}\,\bigl|\x-\bm m(\rho(\cdot,t))\bigr|^2$, and pays $\tfrac{q_T}{2}\,|\x-\bm c|^2$ at $t=1$. We take $\rho_0=\mathcal{N}(0,I_2)$, $q=1/2$, $q_T=2$ and $\bm c=(2,1)$. The action is strictly convex in the collection of particle trajectories, so the equilibrium is unique; since the running cost is concave in the density, this uniqueness comes from convexity in the flow map rather than in the density and momentum variables (Remark~\ref{rem:continuous-optimality}). Its flow map is affine.
\begin{equation}\label{eq:lq-affine-map}
  \x^\ast(\X,t)=\frac{tq_T}{1+q_T}\,\bm c+\varphi(t)\X,
  \qquad
  \varphi(t)=\cosh(\sqrt q\,t)+b\sinh(\sqrt q\,t),
\end{equation}
where $b$ is determined by $\varphi'(1)=-q_T\varphi(1)$. Across $20{,}000$ fresh samples from the initial distribution and all time steps, the root-mean-square (RMS) position error is $0.081\%$ and the maximum position error is $2.07\%$, both relative to the RMS displacement from initial to terminal position under the exact map. On the same evaluation samples and time grid, the total cost of the trained flow is about $0.00013\%$ higher than that of the exact discrete solution (Appendix~\ref{app:calibration}). The learned flow thus closely matches the sampled particle trajectories and nearly attains the minimum total cost. Figure~\ref{fig:lq-snapshots} compares the trained and exact particle clouds along the flow.

\subsubsection{A non-affine exact map}\label{sec:nonaffine-validation}

The exact map above is affine. To test whether the method also
represents a nonlinear deformation, we use \eqref{eq:lagrangian-action} with $T=1$, no interaction
($\cF=0$), and a terminal cost linear in the terminal density,
\begin{equation}\label{eq:softabs-cost}
  \cG[\rho] = \int g\,\dd\rho,
  \qquad
  g(\x) = \kappa\Bigl(\sqrt{1+(x^{(1)}-2)^2}-1\Bigr),
  \quad \kappa = 10,
\end{equation}
with initial law $\rho_0=\mathcal{N}((-2,0),0.3^2I_2)$, so that the agent starting at $\X$ pays $\int_0^1\tfrac12\bigl|\partial_t\x(\X,t)\bigr|^2\,\dd t + g\bigl(\x(\X,1)\bigr)$.
The minimizing trajectory is a straight line from $\X$ to the endpoint
$\bm y$ that minimizes $\tfrac12|\bm y-\X|^2+g(\bm y)$. In the first coordinate,
stationarity gives
\begin{equation}\label{eq:softabs-endpoint}
  \bigl(y^{(1)}-X^{(1)}\bigr)
  +\frac{\kappa\,(y^{(1)}-2)}{\sqrt{1+(y^{(1)}-2)^2}}=0.
\end{equation}
The endpoint objective is strictly convex in the first coordinate. We find its unique minimizer by solving the stationarity equation by bisection between $X^{(1)}$ and $2$. The second coordinate is unchanged.
On $8{,}192$ fresh samples from the initial distribution, the mean pointwise error in the first coordinate is $2.6\times10^{-3}$, approximately $0.07\%$ of the mean displacement. In the second coordinate, the mean absolute error relative to the identity map is $3.2\times10^{-3}$.

\subsubsection{Entropy running cost: testing Jacobian-based density evaluation}\label{sec:entropic-validation}

\begin{figure}[!htbp]
  \centering
  \includegraphics[width=\textwidth]{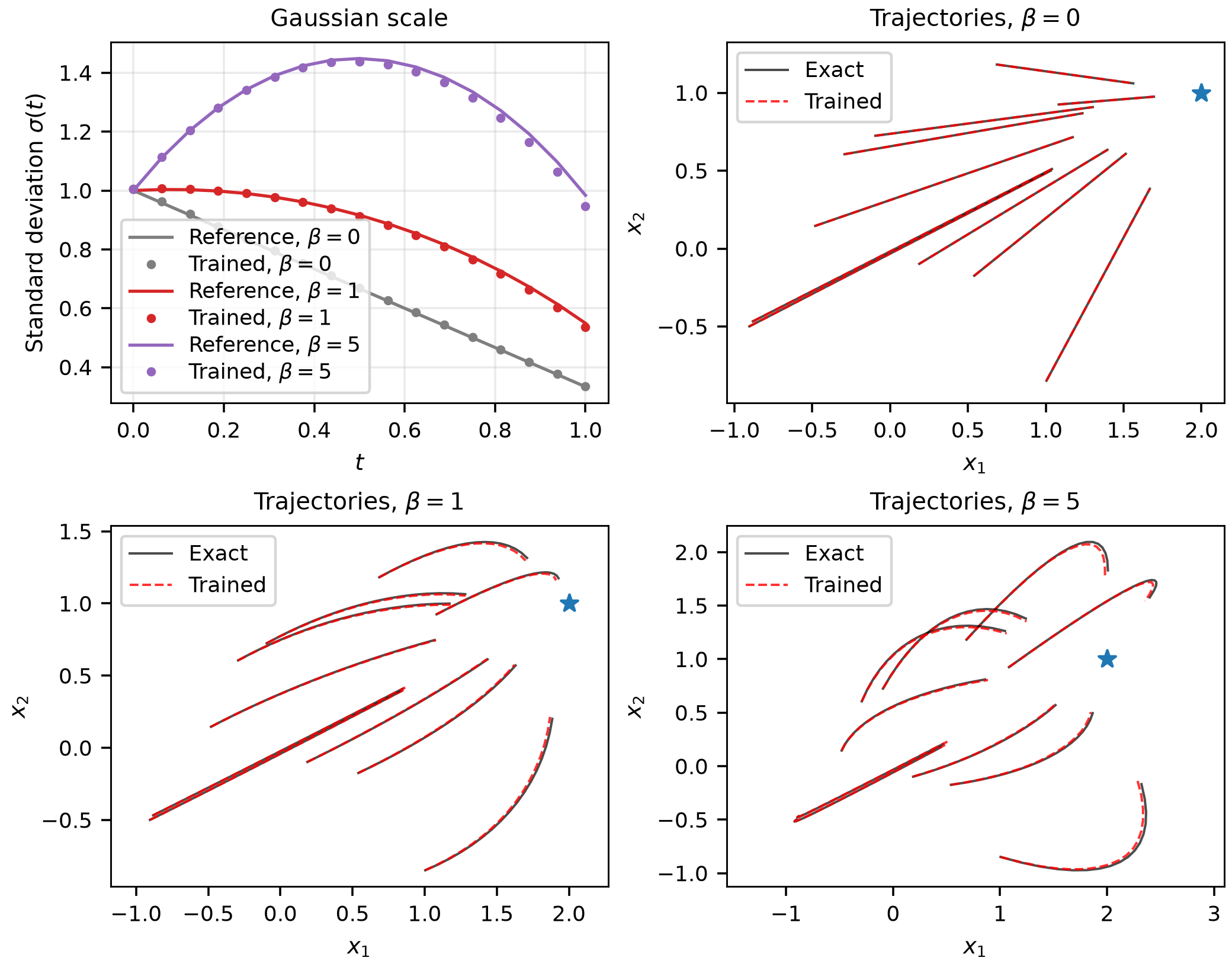}
  \caption{Entropy with Jacobian-based density evaluation in $d=2$. Top left: continuum references for $\sigma(t)$ (lines) and trained flows (markers). Other panels: reference (solid) and trained (dashed) particle trajectories.}
  \label{fig:entropic}
\end{figure}

The costs in the two preceding problems depend only on the agent positions and velocities and do not involve the Jacobian. To test the Jacobian-based density evaluation in a functional of the local density, we next consider a potential MFG with entropy as the running cost, i.e.,
\[
  \cF[\rho] = \beta \int \rho \log \rho \,\dd\x,
  \qquad \beta \in \{0, 1, 5\},
\]
in the formulation \eqref{eq:lagrangian-action}, with the terminal cost, horizon and initial law of the linear--quadratic problem \eqref{eq:lq-cost}. The entropy depends directly on the population density, which is computed from the accumulated Jacobian:
\[
  \log\rho^n(\x^n(\X))=\log\rho_0(\X)-\log J^n(\X).
\]
The exact equilibrium is Gaussian, with map $\x^\ast(\X,t)=\bm m(t)+\sigma(t)\X$, where
\[
  \ddot\sigma = -\beta/\sigma, \qquad \sigma(0) = 1, \qquad \dot\sigma(1) = -q_T\,\sigma(1),
\]
and we compute the reference by a shooting method. In $d=2$, we evaluate the trained flows on $20{,}000$ fresh samples from the initial distribution. For $\beta=0,1,5$, the RMS trajectory errors relative to the corresponding discrete isotropic-affine reference solutions (Appendix~\ref{app:calibration}) are $0.015\%$, $0.126\%$ and $0.358\%$, respectively. When the reference and trained flows are evaluated on the same samples, their actions differ by at most $0.0011\%$ of the \emph{total cost magnitude}, defined as the sum of the absolute values of the kinetic, entropy and terminal costs. We also compare the log-density computed from the Jacobian, $\log\rho_0(\X)-\log J^n(\X)$, with the log-density of the continuum Gaussian reference at $\x^n(\X)$. Over all evaluation particles and time steps, their difference has RMS $1.5\times10^{-3}$, $2.7\times10^{-2}$ and $3.8\times10^{-2}$ nats for $\beta=0,1,5$, and its largest magnitude, $0.68$ nats, occurs in the far tails. At $\beta=5$, the population expands before the terminal cost draws it back, and the learned trajectories remain close to the reference throughout (Figure~\ref{fig:entropic}).

The reference problem factorizes across coordinates, so we extend the
trajectory and objective comparisons to $d=10$. At $\beta=1$, runs using exact determinants have RMS trajectory errors of $0.12\%$ in $d=2$ and $0.49$--$0.53\%$ across three seeds in $d=10$; the covariance errors remain comparable in size to the sampling error.
Appendix~\ref{app:calibration} reports the full dimension sweep, a refinement study, and a comparison with a stochastic trace estimator.

\subsection{Gaussian-kernel repulsion beyond the Gaussian family}\label{sec:nonlocal-2d}

We now turn to a nonlocal problem whose equilibrium is not
available in closed form. Its initial density and terminal target are
Gaussian. If the optimal densities stayed Gaussian, affine flow maps would
suffice. We show that they do not: with Gaussian-kernel repulsion, the discrete
action can be lowered strictly below its minimum over paths with Gaussian
marginals (Corollary~\ref{cor:strict-gap}), so a general, non-affine flow map is needed. The example then tests
whether the method captures this non-affine deformation. We use the optimized affine path as a reference. With Gaussian initial data, affine maps
preserve Gaussianity, so we can evaluate the kinetic, interaction and terminal costs exactly
from the means and covariances. We
address two questions: whether an affine path can be improved by an
explicit, globally invertible nonlinear correction, and whether a flow trained
from random initialization finds such a non-affine deformation. The
explicit corrections give reference values for the action of the trained
flows.

We consider the instance of \eqref{eq:lagrangian-action} on the horizon $T=1$
with
\begin{equation}\label{eq:nonlocal-d2-cost}
  \cF[\rho]=\frac{\lambda_W}{2}\iint W(\x-\bm y)\,\rho(\x)\,\rho(\bm y)\,\dd\x\,\dd\bm y,
  \qquad
  \cG[\rho]=\lambda_{\mathrm{KL}}\,\mathrm{KL}\bigl(\rho\,\|\,\rho_{\mathrm{tar}}\bigr),
\end{equation}
where $W(\bm z)=2\exp(-\bm z^\top A\bm z/4)$, $\lambda_W=30$,
$\lambda_{\mathrm{KL}}=100$, $\rho_0=\mathcal N(0,I_2)$ and
$\rho_{\mathrm{tar}}=\mathcal N(\bm m,\Sigma)$. The instance is
constructed so that the target and the kernel have different principal axes:
$\Sigma$ has eigenvalues $0.6$ and $1.6$, $A$ has eigenvalues $0.7$ and $1.3$
with eigenvectors rotated relative to those of $\Sigma$, and $\bm m$ has length
$\sqrt5$ and points along the eigenvector of $\Sigma$ with eigenvalue $0.6$.
The entries of $\bm m$, $\Sigma$ and $A$ are provided with the code.
Since $\Sigma$ and $A$ do not
commute, the problem does not separate into scalar problems. All costs in
this subsection are values of the discrete action \eqref{eq:discrete-action}
with $N=16$.

\paragraph{The discrete action on node maps.}
Throughout this subsection we regard \eqref{eq:discrete-action} as a
functional $\cJ_\tau(\x)$, as in Remark~\ref{rem:discrete-optimality},
of the sequence of node maps
$\x=(\x^0,\dots,\x^N)$ with $\x^0=\mathrm{id}$. We write the kinetic term
using the increments $\x^{n+1}-\x^n$ between consecutive node maps. The
displacement parameterization \eqref{eq:residual-dynamics} is the special case
$\x^{n+1}=\x^n+\tau\Uvec_\theta^n(\x^n)$, and conversely any sequence of
invertible node maps has this form with the displacement fields
$\Uvec^n=\tau^{-1}(\x^{n+1}-\x^n)\circ(\x^n)^{-1}$; the comparison paths below are
of this form with explicit, non-neural displacement fields. An
affine path $\x^n_{\rm aff}(\X)=M_n\X+\bm b_n$, $M_0=I$, is called
nondegenerate if $(1-s)M_n+sM_{n+1}$ is invertible for all $n$ and all
$s\in[0,1]$, so that its node maps and their within-step linear interpolants
are invertible; the optimal-transport lift used below has this property
(Appendix~\ref{app:nonlocal-comparators}). For $n=1,\dots,N-1$ let
\begin{equation}\label{eq:interaction-gradient}
  \bm g_n(\X)=\tau\lambda_W\,
  \E_{\X'\sim\rho_0}\bigl[\nabla W\bigl(\x^n_{\rm aff}(\X)-\x^n_{\rm aff}(\X')\bigr)\bigr]
\end{equation}
be the $L^2(\rho_0)$ gradient of the interaction term at node $n$, let $\Pi$ be
the $L^2(\rho_0)$-orthogonal projection onto affine maps $\X\mapsto B\X+\bm c$,
and set $\bm\eta_n=\Pi\bm g_n-\bm g_n$, the negative non-affine part of the
interaction gradient.

\begin{proposition}[Nonlinear improvement of affine paths]\label{prop:affine-descent}
Let $\rho_0=\mathcal N(0,I_d)$ and $\lambda_W>0$, let $N\ge2$, let $\cG$ be any terminal
functional, and let $W(\bm z)=2\exp(-\bm z^\top A\bm z/4)$ with $A$
symmetric positive definite. Let $\x_{\rm aff}$ be a nondegenerate affine path
with finite terminal cost $\cG[(\x_{\rm aff}^N)_\#\rho_0]$, and
for a symmetric positive definite $G\in\R^{(N-1)\times(N-1)}$ set
$\bm\zeta_n=\sum_{m=1}^{N-1}G_{nm}\bm\eta_m$ for $1\le n\le N-1$ and
$\bm\zeta_0=\bm\zeta_N=0$. Then every $\bm\eta_n$ is a nonzero smooth map
with bounded derivative,
\begin{equation}\label{eq:affine-descent-slope}
  \frac{\dd}{\dd\varepsilon}\,\cJ_\tau(\x_{\rm aff}+\varepsilon\bm\zeta)\Big|_{\varepsilon=0}
  =-\sum_{n,m=1}^{N-1}G_{nm}\,\E\langle\bm\eta_n,\bm\eta_m\rangle<0,
\end{equation}
and there is $\varepsilon_0>0$ such that for every
$\varepsilon\in(0,\varepsilon_0]$ the path $\x_{\rm aff}+\varepsilon\bm\zeta$
has the same initial and terminal maps as $\x_{\rm aff}$, each of its node
maps and each linear interpolant between consecutive node maps is a
$C^\infty$ diffeomorphism of $\R^d$, and
$\cJ_\tau(\x_{\rm aff}+\varepsilon\bm\zeta)<\cJ_\tau(\x_{\rm aff})$.
\end{proposition}

\begin{proof}
\emph{Closed form and moments.} Since
$\x^n_{\rm aff}(\X)-\x^n_{\rm aff}(\X')=M_n(\X-\X')$ with $\X'$ Gaussian, the
expectation in \eqref{eq:interaction-gradient} is a Gaussian convolution,
and Appendix~\ref{app:nonlocal-comparators} evaluates it as
$\bm g_n(\X)=-c_nC_nM_n\X\exp(-\X^\top Q_n\X/2)$ with $c_n>0$ and $C_n$,
$Q_n$ symmetric positive definite. This map is odd, so $\E\bm g_n=0$, and
since $\E[\X\X^\top]=I$ its affine projection is
$\Pi\bm g_n=\E[\bm g_n\X^\top]\X$. Hence
\[
  \bm\eta_n(\X)=c_nC_nM_n\bigl[\X e^{-\X^\top Q_n\X/2}-D_n\X\bigr],
  \qquad
  D_n=\E\bigl[\X\X^\top e^{-\X^\top Q_n\X/2}\bigr],
\]
which is nonzero because $\X e^{-\X^\top Q_n\X/2}$ is not affine, and is
smooth with bounded derivative because it is a Gaussian factor times a
polynomial plus a linear map. By construction $\E\bm\eta_n=0$ and
$\E[\bm\eta_n\X^\top]=0$: each $\bm\eta_n$, and therefore each
$\bm\zeta_n$, is $L^2(\rho_0)$-orthogonal to all affine maps.

\emph{First variation.} The kinetic term contributes
\[
  \tau^{-1}\sum_{n=0}^{N-1}\E\bigl\langle\x^{n+1}_{\rm aff}-\x^n_{\rm aff},\,
  \bm\zeta_{n+1}-\bm\zeta_n\bigr\rangle,
\]
and every increment
$\x^{n+1}_{\rm aff}-\x^n_{\rm aff}$ is affine in $\X$, so each term
vanishes. The terminal term does not change because $\bm\zeta_N=0$. For the
interaction term, the symmetry of $W$ gives the derivative
$\sum_{n=1}^{N-1}\E\langle\bm g_n,\bm\zeta_n\rangle$, and orthogonality
gives
$\E\langle\bm g_n,\bm\zeta_n\rangle
 =\E\langle\bm g_n-\Pi\bm g_n,\bm\zeta_n\rangle
 =-\sum_mG_{nm}\E\langle\bm\eta_n,\bm\eta_m\rangle$.
Summing over $n$ gives $-\tr(GK)$, where
$K_{nm}=\E\langle\bm\eta_n,\bm\eta_m\rangle$ is the Gram matrix of
$(\bm\eta_n)$; $K$ is positive semidefinite and nonzero, so
$\tr(GK)\ge\lambda_{\min}(G)\tr K>0$. The function
$\varepsilon\mapsto\cJ_\tau(\x_{\rm aff}+\varepsilon\bm\zeta)$ is
differentiable, its kinetic part being quadratic in $\varepsilon$, its
interaction part involving bounded kernel derivatives and perturbations
of at-most-linear growth under the Gaussian source, and its terminal part
constant; so it decreases strictly on
some interval $(0,\varepsilon_1]$.

\emph{Invertibility.} Fix $n$ and $s\in[0,1]$. The interpolant between
nodes $n$ and $n+1$ is $\X\mapsto M_{n,s}\X+\bm b_{n,s}+\varepsilon\bm\zeta_{n,s}(\X)$
with $M_{n,s}=(1-s)M_n+sM_{n+1}$, $\bm b_{n,s}=(1-s)\bm b_n+s\bm b_{n+1}$, and
$\bm\zeta_{n,s}=(1-s)\bm\zeta_n+s\bm\zeta_{n+1}$, which factors as
$M_{n,s}\bigl(\X+\varepsilon M_{n,s}^{-1}\bm\zeta_{n,s}(\X)\bigr)+\bm b_{n,s}$. Let
$L=\max_n\sup_{\X}\|D\bm\zeta_n(\X)\|_2<\infty$ and
$\sigma_*=\min_{n,s}\sigma_{\min}(M_{n,s})$, which is positive by
nondegeneracy and compactness. If $\varepsilon L<\sigma_*$, the map
$\X\mapsto\varepsilon M_{n,s}^{-1}\bm\zeta_{n,s}(\X)$ is a contraction, so
the bracket is a bijection of $\R^d$ by the Banach fixed-point theorem, with
everywhere invertible derivative, hence a $C^\infty$ diffeomorphism by the
inverse function theorem. The node maps are the case $s=0$. Taking
$\varepsilon_0=\min\{\varepsilon_1,\sigma_*/(2L)\}$ completes the proof.
All these maps preserve orientation: their Jacobian determinants depend
continuously on time along the path and on the amplitude in
$[0,\varepsilon_0]$, never vanish, and equal one for the initial identity map.
\end{proof}

We use $G=I$ for the nodewise correction and $G=H^{-1}$ for the time-smoothed
correction, where $H$ is the kinetic Hessian on the interior nodes
(Appendix~\ref{app:nonlocal-comparators}). The proof
is constructive and does not assume that the affine family attains its
infimum.
For a Gaussian target, the paths with Gaussian marginals do attain
their infimum, at a nondegenerate affine path, and the proposition then gives a
strict gap that requires no numerical evaluation.

\begin{corollary}[Strict gap below the Gaussian family]\label{cor:strict-gap}
Under the assumptions of Proposition~\ref{prop:affine-descent}, let
$\cG=\lambda_{\mathrm{KL}}\,\mathrm{KL}(\,\cdot\,\|\,\rho_{\mathrm{tar}})$ with
$\lambda_{\mathrm{KL}}>0$ and $\rho_{\mathrm{tar}}=\mathcal N(\bm m,\Sigma)$,
$\Sigma\succ0$. Among the paths whose node marginals are all Gaussian,
$\cJ_\tau$ attains its minimum at a nondegenerate affine path, and this minimum
is strictly larger than the infimum of $\cJ_\tau$ over all paths.
\end{corollary}

\begin{proof}
Let a path have node marginals $\mathcal N(\bm b_n,S_n)$, with $\bm b_0=0$ and
$S_0=I$. Its kinetic term is at least
$\sum_nW_2^2(\rho^n,\rho^{n+1})/(2\tau)$, and its interaction and terminal
terms depend only on the marginals. The squared Wasserstein distance between
Gaussians is the squared distance of the means plus the squared Bures distance
$d_B^2(S,R)=\tr S+\tr R-2\tr(R^{1/2}SR^{1/2})^{1/2}$ of the covariances
\cite{bhatia2017bures}, and the interaction energy of $\mathcal N(\bm b,S)$ is
$\lambda_W\det(I+SA)^{-1/2}$. Hence
\begin{align*}
 \cJ_\tau\ge\Phi(\bm b,S)
 :={}&\sum_{n=0}^{N-1}\frac{|\bm b_{n+1}-\bm b_n|^2+d_B^2(S_n,S_{n+1})}{2\tau}
 +\tau\lambda_W\sum_{n=0}^{N-1}\det(I+S_nA)^{-1/2}\\
 &+\lambda_{\mathrm{KL}}\,\mathrm{KL}\bigl(\mathcal N(\bm b_N,S_N)\,\|\,\rho_{\mathrm{tar}}\bigr).
\end{align*}
We minimize $\Phi$ over the means and over positive semidefinite covariances.
On each sublevel set the kinetic part bounds the second moments. The two sums
are continuous, and the terminal term is lower semicontinuous and infinite
when $S_N$ is singular. A minimizer therefore exists, and it has $S_N\succ0$.

Suppose that some covariance of the minimizer is singular, and let $S_n$,
$1\le n\le N-1$, be the first one, so that $P=S_{n-1}\succ0$. Replace $S_n$ by
$S_n+\delta I$ with $\delta>0$. The matrix $P^{1/2}S_nP^{1/2}$ has a zero
eigenvalue, and the matrix square root is operator monotone, so
\[
 \tr\bigl(P^{1/2}S_nP^{1/2}+\delta P\bigr)^{1/2}
 \ge\tr\bigl(P^{1/2}S_nP^{1/2}\bigr)^{1/2}+\sqrt{\delta\,\lambda_{\min}(P)},
\]
and the corresponding trace for the pair $(S_n,S_{n+1})$ does not decrease.
The linear trace terms of the two Bures distances increase by $2d\delta$ in
total, and $\det(I+S_nA)$ does not decrease. Hence $\Phi$ changes by at most
$\bigl(d\delta-\sqrt{\delta\,\lambda_{\min}(P)}\bigr)/\tau$, which is negative
for small $\delta$. This contradicts minimality.

All covariances of the minimizer are therefore positive definite. The optimal
transport maps $T_n$ between consecutive centered marginals are then symmetric
positive definite, and $M_{n+1}=T_nM_n$ with $M_0=I$ defines a nondegenerate
affine path whose action equals $\min\Phi$
(Appendix~\ref{app:nonlocal-comparators}). This path minimizes $\cJ_\tau$ among
the paths with Gaussian marginals and has finite terminal cost, and
Proposition~\ref{prop:affine-descent} provides a path with strictly smaller
action.
\end{proof}

Corollary~\ref{cor:strict-gap} holds in every dimension but gives no
size for the gap. For the
present instance, evaluating the perturbation at a finite amplitude gives the
following quantitative bound.

\begin{corollary}[Gap below the Gaussian family for the instance \eqref{eq:nonlocal-d2-cost}]\label{cor:certified-gap}
For the data of this subsection at $N=16$, every path whose marginals are
all Gaussian has $\cJ_\tau\ge14.8388$. The path
$\x_{\rm aff}+\tfrac25\bm\zeta$ of Proposition~\ref{prop:affine-descent},
with $\x_{\rm aff}$ the optimized affine path and $G=H^{-1}$, satisfies the
contraction condition of the proof with constant $0.609$, so it is globally
invertible, and has $\cJ_\tau\le14.6587$. The infimum of the discrete action
is therefore at least $0.180$ below its infimum over paths with Gaussian
marginals.
\end{corollary}

The lower bound follows from the convexity of the covariance objective. The
bound applies to every path with Gaussian marginals, including non-affine
paths. Affine transports minimize the kinetic cost between consecutive
Gaussian marginals, and the interaction and terminal terms depend only on the
marginals. The upper bound is a second-order Taylor bound along $\bm\zeta$. Both
bounds are evaluated in interval arithmetic
(Appendix~\ref{app:nonlocal-comparators}).

\paragraph{Comparison paths.}

Optimizing over the mean and covariance paths gives an action of
approximately $14.8389$. By the lower bound in
Appendix~\ref{app:nonlocal-comparators}, no path with Gaussian marginals can
reduce this action by more than $3\times10^{-5}$. We construct two comparison paths by taking finite steps along the descent directions in
Proposition~\ref{prop:affine-descent}. Both keep the
endpoint maps and satisfy the contraction condition of the proof with
constant $0.8$, so they are globally invertible.

\paragraph{Training and evaluation.}
We train a displacement network of width $64$ and depth $3$ from random
initialization with Adam on the paired Stein objective
\eqref{eq:paired-gaussian-objective}; the schedule is given in
Appendix~\ref{app:training-protocol}. We report two runs with different
random seeds. Each trained flow is evaluated by Monte Carlo integration on
independent samples with the raw estimator \eqref{eq:gaussian-kl-expanded},
and Table~\ref{tab:nonlocal-standalone} reports the mean and its standard
error. Appendix~\ref{app:estimator-comparison}
compares training with the raw and paired Stein estimators from the same
initialization.

\begin{table}[!htbp]
 \centering
 \small
 \begin{tabular}{lc}
 \toprule
 Path or flow & Objective\\
 \midrule
 Optimized affine path & 14.8389\\
 Nodewise path, $G=I$, $\varepsilon=0.4213$ & 14.7401\\
 Time-smoothed path, $G=H^{-1}$, $\varepsilon=0.5255$ & 14.5515\\
 Trained flow, first run & $14.5405\pm0.0008$\\
 Trained flow, second run & $14.5397\pm0.0008$\\
 \bottomrule
 \end{tabular}
 \caption{Nonlocal problem in $d=2$ at $N=16$: values of the discrete
 action. The affine value is computed in closed form and the costs of the two comparison paths by Gaussian quadrature. The trained flows are evaluated by Monte
 Carlo integration, and $\pm$ denotes the standard error.}
 \label{tab:nonlocal-standalone}
\end{table}

Both trained flows have estimated costs near $14.540$, about $0.30$ ($2\%$)
below the minimum cost among paths with Gaussian marginals. Their costs are
$0.011$ and $0.012$ below the cost of the time-smoothed path,
respectively. Relative to the optimized affine path, the time-smoothed path therefore achieves about $96\%$ of the cost reduction achieved by
either trained flow.
We use these action values as a diagnostic. They show that the trained
flows have left the Gaussian family, by a margin comparable to that of the
best explicit correction. The deformation itself is described next.

\begin{figure}[!htbp]
 \centering
 \includegraphics[width=\textwidth]{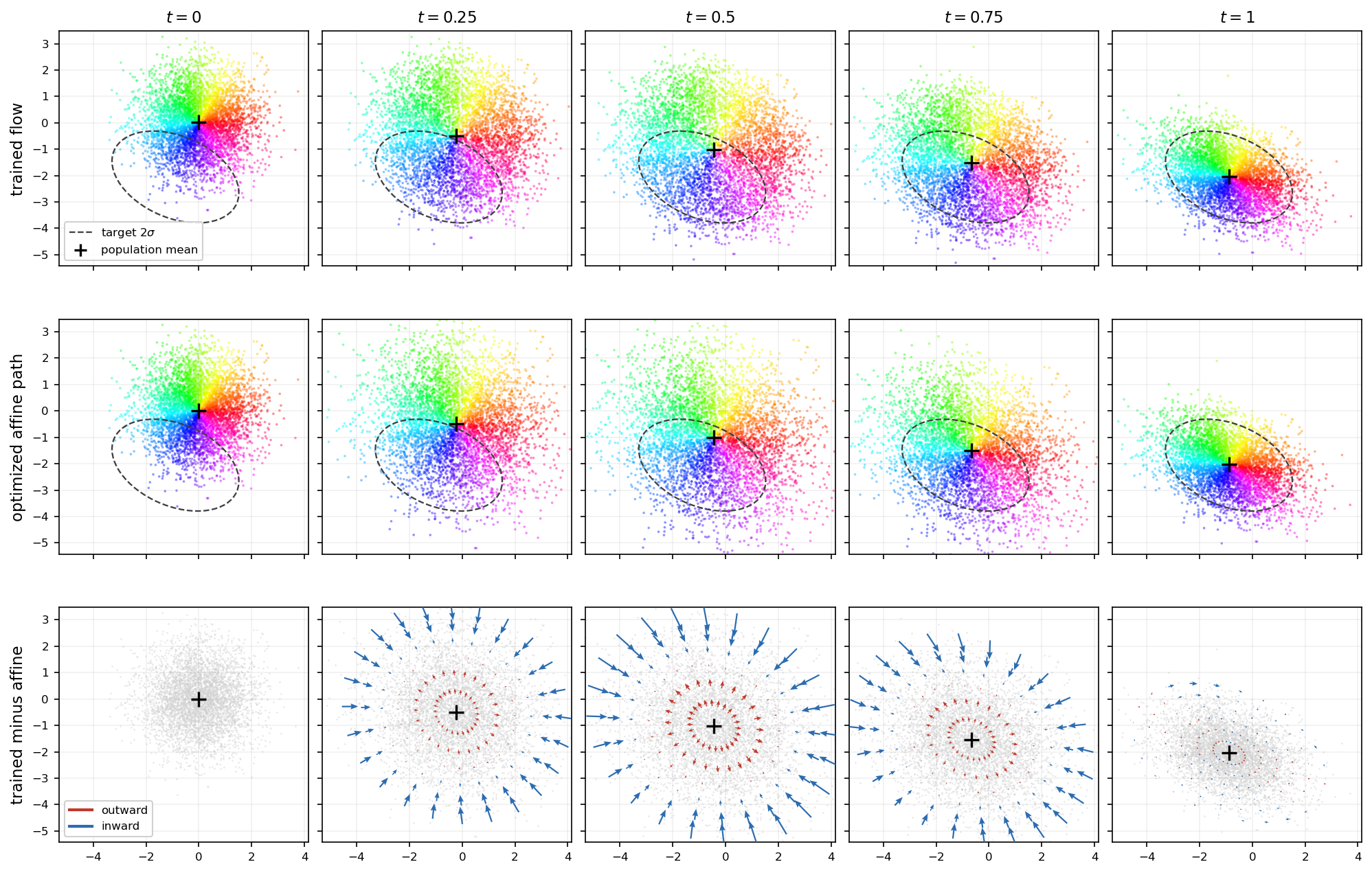}
 \caption{Nonlocal problem in $d=2$. Top: trained flow (first run) at five
 times, with particles colored by the polar angle of their initial position
 $\X$. The cross marks the population mean and the dashed curve shows the
 $2\sigma$ ellipse of $\rho_{\mathrm{tar}}$. Middle: the optimal affine path
 from the same initial positions. Bottom: displacement of the trained flow
 relative to the affine path. Initial positions lie on a polar grid with
 $|\X|\in\{0.5,1,\ldots,3\}$. Arrows start at the corresponding positions
 on the affine path. Red arrows point away from the population mean and blue
 arrows toward it. The two clouds have similar means and covariance traces, while the
 trained map moves the core outward and the tails inward at interior times
 and returns to a nearly affine map at $t=1$.}
 \label{fig:nonlocal-d2-snapshots}
\end{figure}

Figure~\ref{fig:nonlocal-d2-snapshots} shows the deformation relative
to the affine path. In mean and covariance trace the trained flow stays
close to the optimized affine path: the population means agree to $10^{-2}$
and the covariance traces to within $2.4\%$ at every time
node. Despite this agreement in the moments, the learned map is non-affine. Relative to the affine path,
particles initially near the origin are carried outward by up to $0.33$
at mid-horizon, while those initially in the tails ($|\X|>2.5$) are drawn
inward by approximately $0.75$ on average.
The terminal map is nearly affine again, with a root-mean-square
difference of $0.04$.  The two runs learn similar corrections: their positions differ by $0.04$
root-mean-square at mid-horizon, compared with a difference of $0.28$ from
the affine path.

For both trained flows, interval arithmetic gives a global
certificate: the symmetric part of
each step Jacobian is uniformly positive definite on $\R^2$. This property
holds throughout each time step because the partial-step Jacobian is a convex
combination of the identity matrix and the full-step Jacobian. The flow maps
are therefore globally invertible at every time node and throughout each
step. The determinant checks described at the beginning of
Section~\ref{sec:validation}, by contrast, hold only at the sampled
evaluation particles.

\paragraph{Matched comparison with a spline flow.}
The last experiment gives a reference point for the computational cost
of the displacement parameterization. It is not intended to rank the two
solvers.
To provide a learned baseline, we compare the displacement-based solver with an adapted implementation of
the coupling-based flow of Huang et al.~\cite{huang2023bridging}, built from
LU-linear and rational-quadratic spline layers. Both solvers minimize the
same discrete action on the same time grid, with the same sampling scheme and
the same final evaluation.
We train both solvers on one CPU core per run, using
the same wall-clock budgets and the same three initialization seeds. In
preliminary runs, we select the training estimator and initial learning rate
separately for each solver
(Appendix~\ref{app:comparison-provenance}).

At $2400$ seconds the spline flow reaches a lower objective, by $0.010$ on
average. At $4800$ seconds the two solvers agree within the spread across
initializations. The displacement network has $8706$ parameters and the spline
flow $585248$; a spline flow with $9408$ parameters performs similarly to the
larger one. Every value in Table~\ref{tab:nonlocal-matched} lies below the cost of the time-smoothed path in Table~\ref{tab:nonlocal-standalone}, and
both solvers still improve between the two budgets.

\begin{table}[!htbp]
 \centering
 \small
 \begin{tabular}{lrcc}
 \toprule
 Solver & Budget (s) & Objective & SD across runs\\
 \midrule
 Displacement & 2400 & 14.5454 & 0.0063\\
 Spline & 2400 & 14.5351 & 0.0014\\
 Displacement & 4800 & 14.5338 & 0.0028\\
 Spline & 4800 & 14.5315 & 0.0006\\
 \bottomrule
 \end{tabular}
 \caption{Comparison of the two solvers on the nonlocal problem at equal
 wall-clock budgets; lower is better. Each row reports the mean total cost and its standard deviation across three training runs.
For every row, the estimated standard error from numerical integration is at most $0.0025$.}
 \label{tab:nonlocal-matched}
\end{table}

\subsection{A coupled nonlocal problem in \texorpdfstring{$d=10$}{d=10}}\label{sec:highd-nonlocal}

The nonlocal problem above is two-dimensional, and the
ten-dimensional entropy test of Section~\ref{sec:entropic-validation}
factorizes across coordinates.
We therefore ask whether the method handles a nonlocal interaction in
ten dimensions when the coordinates are coupled. At zero interaction strength, the exact solution is known. At positive interaction strengths
no reference solution is available, and by Corollary~\ref{cor:strict-gap},
applied after rescaling the kernel, paths with Gaussian marginals are again
not optimal. In this regime, we measure how much the population spreads and how the interaction energy changes.

We consider the instance of \eqref{eq:lagrangian-action} on the
horizon $T=1$ in $d=10$ with
\begin{equation}\label{eq:nonlocal-d10}
  \cF[\rho]=\frac{\lambda_W}{2}\iint W_d(\x-\bm y)\,\rho(\x)\,\rho(\bm y)\,\dd\x\,\dd\bm y,
  \qquad
  \cG[\rho]=\lambda_{\mathrm{KL}}\,\mathrm{KL}\bigl(\rho\,\|\,\rho_{\mathrm{tar}}\bigr).
\end{equation}
Here $\rho_0=\mathcal{N}(0,I_{10})$ and $\rho_{\mathrm{tar}}=\mathcal{N}(\bm m_d,\Sigma_d)$, with $\bm m_d=\sqrt5\,R\bm e_1$ and $\Sigma_d=R\,\mathrm{diag}(0.6,\ldots,1.6)R^\top$. We take $W_d(\bm z)=d\exp[-\bm z^\top A_d\bm z/(2d\sigma_W^2)]$, where $A_d$ has eigenvalues between $0.7$ and $1.3$ and its eigenvectors are the columns of a second fixed rotation matrix. Since $\Sigma_d$ and $A_d$ do not commute, \eqref{eq:nonlocal-d10} does not reduce to independent scalar problems. We set $\sigma_W=0.3$, $\lambda_W\in\{0,200,400\}$ and $\lambda_{\mathrm{KL}}=100$, and use exact per-step determinants.
For $\lambda_W=0$, the Gaussian optimizer is known. We compare the Gaussian with the learned terminal mean and covariance to the exact terminal Gaussian. We divide their Wasserstein-2 distance by the Wasserstein-2 distance from the source to the exact terminal Gaussian. For the same construction in $d=2,5,10$, this relative error is $0.25\%$, $0.45\%$, and $0.92\%$, respectively. The terminal KL to the target, computed from the map density, is of order $10^{-5}$ per dimension.

\begin{figure}[!htbp]
  \centering
  \includegraphics[width=\textwidth]{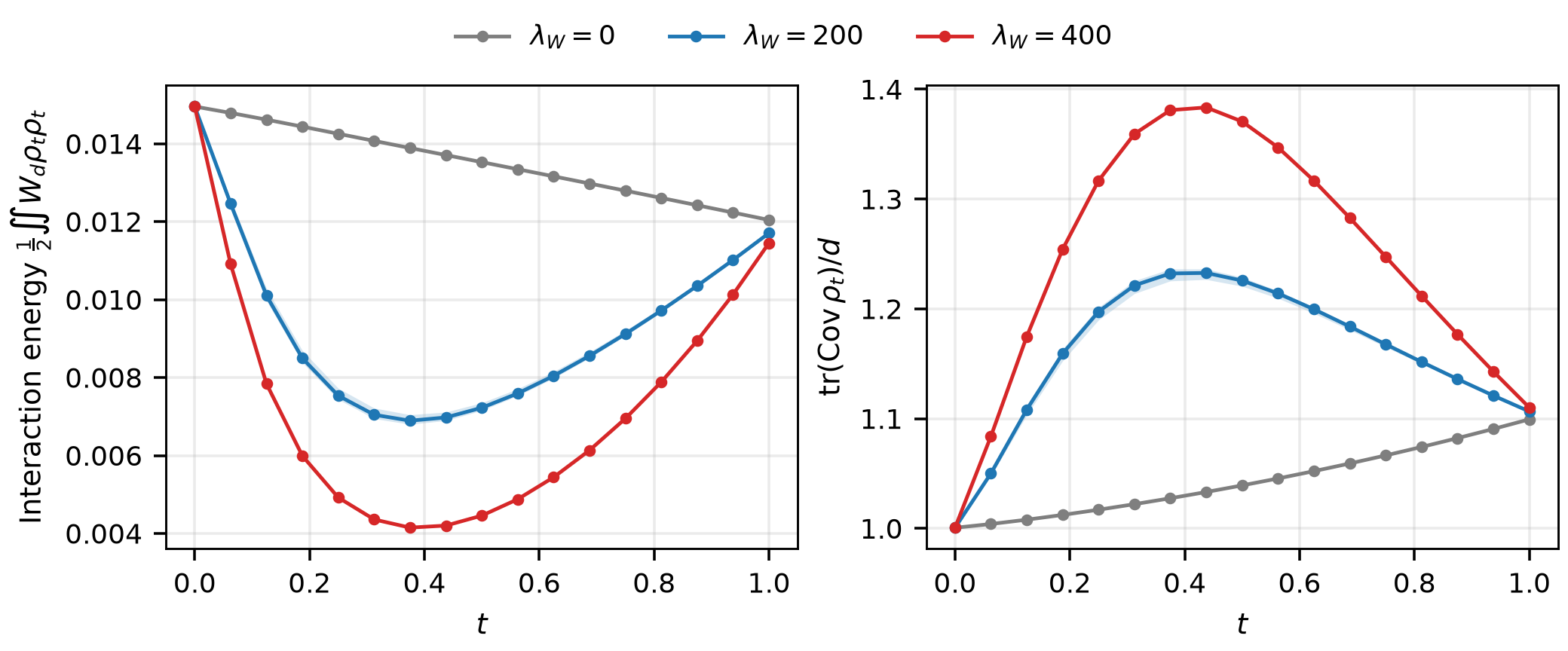}
  \caption{Nonlocal repulsion in $d=10$ over three seeds. Left: interaction energy along the flow. Right: normalized covariance trace $\tr\mathrm{Cov}[\rho(\cdot,t)]/d$. Shaded bands span the three seeds.}
  \label{fig:nonlocal-d10}
\end{figure}

As $\lambda_W$ increases, the interaction energy decreases by $(32.9\pm0.7)\%$ at $\lambda_W=200$ and by $(48.5\pm0.1)\%$ at $\lambda_W=400$, relative to the run with $\lambda_W=0$ and the same seed. The reported uncertainties are standard deviations of the percentage reductions across the three seeds (Figure~\ref{fig:nonlocal-d10} and Table~\ref{tab:coupled}). At mid-horizon, the normalized covariance trace rises from $1.04$ to $1.23$ and $1.37$, and the kinetic action from $2.60$ to $2.85$ and $3.27$. The learned flow thus spreads the population to reduce the interaction energy before contracting toward the terminal target.

We measure the terminal mismatch by computing the KL divergence from the map
density to the target density ($K_{\rm plug}$ in Table~\ref{tab:coupled}, defined in
Appendix~\ref{app:repulsive}). The terminal density can differ from the target even
when their means and covariances agree. All per-step determinants on the evaluation particles are positive, with minimum $0.82$, and the smallest singular value is $0.94$. Doubling $N$ from $16$ to $32$ with the same optimization budget changes the reduction of the interaction energy by less than one percentage point.

\begin{table}[!htbp]
  \centering
  \footnotesize
  \begin{tabular}{lrrrrr}
\toprule
configuration & seeds & kinetic & interaction & $\widehat K_{\rm mom,adj}/d$ & $K_{\rm plug}/d$ \\
 &  & action & energy $E$ & ($\times10^{-5}$) & ($\times10^{-5}$) \\
\midrule
no interaction ($\lambda_W=0$) & 3 & $2.597$ & $0.01361$ & $0.5$ & $2.4$ \\
repulsion ($\lambda_W=200$) & 3 & $2.849$ & $0.00913$ & $1.9$ & $6.0$ \\
stronger repulsion ($\lambda_W=400$) & 3 & $3.267$ & $0.00701$ & $3.2$ & $13.9$ \\
\bottomrule
\end{tabular}

  \caption{Coupled problem in $d=10$: means over three seeds.
$\widehat K_{\rm mom,adj}$ is the bias-adjusted fitted-Gaussian
estimate defined in Appendix~\ref{app:repulsive}. $K_{\rm plug}$ is the
plug-in estimate computed from exact log-Jacobians.
Block standard errors of $K_{\rm plug}/d$ for the individual models
are $1.23$--$1.61$, $1.95$--$2.28$ and $2.15$--$3.17$ for the three rows,
in the displayed units.}
  \label{tab:coupled}
\end{table}

\subsection{A penalized density-constrained corridor}\label{sec:corridor}

The last example concerns local density constraints. The flow map
provides the density along every trajectory, so excess density can be
penalized directly, without reconstructing the density from the particles. We
use the example to examine how far this approach goes and where it is
limited.
In the corridor problem, a spatially varying density cap represents
congestion and walls.\ We penalize excess density at the time nodes and measure
violations between them.
We adapt the two-rooms-and-a-corridor geometry of Sarrazin~\cite[Section~7]{sarrazin2022lagrangian}
and solve the problem with the flow-map discretization and the hinge penalty described below. A total mass $M_{\rm tot}=50$ is initially distributed uniformly in the left room.
The free space consists of the rooms $[0,8]^2$ and $[11,19]\times[0,8]$
and the corridor $[8,11]\times[3.5,4.5]$ that joins them. The density cap is $1$ in free space and $10^{-3}$ in the obstacles, which comprise
the wall slab $8\le x_1\le 11$ outside the corridor and the region outside the rectangle
$[0,19]\times[0,8]$. Across a band of width $0.2$ centered on each wall face, the cap
decreases gradually from the free-space value to the obstacle value.
The terminal cost $\Phi$ is the eikonal arrival time to two exits in the right room. Without the cap, the eikonal coefficients make travel through the walls cheaper than travel through the corridor, so wall avoidance tests the constraint directly. We use $T=600$ and $N=128$ in $d=2$. We enforce the reflection symmetry $x_2\mapsto 8-x_2$ of the corridor problem by
averaging the network's displacement field with its reflected field. Outside its numerical rectangle, the terminal field is continued as
$\Phi(\operatorname{clamp}\x)+|\x-\operatorname{clamp}\x|$, where
$\operatorname{clamp}$ projects onto that rectangle.

We normalize $\rho$ to unit mass and write $m=M_{\rm tot}\rho$ for the physical crowd density and $c(\x)=\rho_{\max}(\x)$ for its cap. The associated hard-cap formulation is
\begin{equation}\label{eq:corridor-potential-mfg}
\begin{aligned}
  \min_{(\rho,\vvec)}\quad
  &\int_0^T\!\!\int_{\R^2}\frac12|\vvec(\x,t)|^2\rho(\x,t)\,\dd\x\dd t
   +\int_{\R^2}\Phi(\x)\rho(\x,T)\,\dd\x,\\
  \text{subject to}\quad
  &\partial_t\rho+\diver(\rho\vvec)=0,
  \qquad \rho(\cdot,0)=\rho_0,
  \qquad M_{\rm tot}\rho(\x,t)\le c(\x)\quad\text{a.e.}
\end{aligned}
\end{equation}
With this smoothing, the transition bands extend into the left room, which
is initially occupied. Along its walls, the cap falls below the initial
physical density $50/64$ on strips that carry $7.8\%$ of the initial mass,
so the initial data do not satisfy the hard constraint. A path of finite
kinetic energy is narrowly continuous in time, so the constraint at times
$t\downarrow0$ would pass to the initial density. Problem
\eqref{eq:corridor-potential-mfg} therefore has no admissible path of finite cost
for these data, and we use it only as a modeling reference. The computations
below therefore concern the finite-penalty problem.

The numerical experiments use the running potential
\begin{equation}\label{eq:corridor-soft-potential}
  \cF_\lambda\bigl[\rho(\cdot,t)\bigr]
  =\lambda\int \rho(\x,t)
  \left(\frac{M_{\rm tot}\rho(\x,t)}{c(\x)}-1\right)_+^2\dd\x
  =\lambda\,\E_{\X\sim\rho_0}\!\left[
  \left(\frac{M_{\rm tot}\rho(\x(\X,t),t)}{c(\x(\X,t))}-1\right)_+^2\right].
\end{equation}
During training, we estimate the reference-domain integral in the second expression by averaging over sampled particles. In this experiment, we apply the discrete congestion penalty at every time node
$t_0,\ldots,t_N$, including the terminal node, with weight $\tau$ at each node. The functional \eqref{eq:corridor-soft-potential} is convex in $\rho$, and its first variation, $\lambda(r-1)_+(3r-1)$ with $r=M_{\rm tot}\rho/c$, gives the congestion coupling in the corresponding MFG. The identity $\log\rho^n(\x^n(\X))=\log\rho_0(\X)-\log J^n(\X)$ gives the density
along each trajectory without reconstructing it from the particle cloud.

No exact solution is available for this problem. We compare the computed
flow with three consequences of the hard-cap formulation. Feasibility requires $m\le c$. With a uniform cap of $1$, the corridor's area of $3$
gives a capacity of $3$, or $6\%$ of the total mass. Integrating the smoothed cap over the
corridor gives a capacity of $2.30$.
For the terminal distribution, we neglect the kinetic term and use the
smoothed cap. In the reference distribution, the density equals the cap wherever the arrival time
$\Phi$ is at most $c^\ast$ and is zero elsewhere. We choose the threshold $c^\ast$ so
that the total mass equals $M_{\rm tot}$. For the arrival-time field used here, this
gives $c^\ast=5.773$.

The neglected kinetic contribution has an estimated scale of $0.31$, about
$5\%$ of $c^\ast$. All density values below are in physical units.

\begin{table}[!htbp]
  \centering
  \footnotesize
  \begin{tabular}{rrrrrr}
\toprule
$\lambda$ & $\lambda_{\rm eff} = \lambda T$ & $\max_n P_{99}(m)$ & $\max_n\max m$ & corridor mass & min $\det$ \\
 &  &  &  & (\% of crowd) &  \\
\midrule
$0.001$ & $0.6$ & $10.668$ & $11.274$ & $9.08$ & $0.423$ \\
$0.01$ & $6$ & $4.386$ & $4.528$ & $6.59$ & $0.516$ \\
$0.1$ & $60$ & $1.979$ & $2.085$ & $5.42$ & $0.676$ \\
$1$ & $600$ & $1.214$ & $1.265$ & $5.71$ & $0.710$ \\
$10$ & $6000$ & $1.048$ & $1.672$ & $4.83$ & $0.655$ \\
$20$ & $12000$ & $1.113$ & $1.147$ & $4.30$ & $0.523$ \\
\addlinespace
$100$ & $60000$ & $1.012$ & $1.018$ & $5.47$ & $0.717$ \\
\bottomrule
\end{tabular}

  \caption{Penalty continuation for the corridor problem. The density columns report the physical density $m$ at the time nodes
along $2{,}048$ trajectories. The corridor capacity is $6\%$ of the crowd. The last row is the final model.}
  \label{tab:corridor}
\end{table}

\begin{figure}[!htbp]
  \centering
  \includegraphics[width=0.9\textwidth]{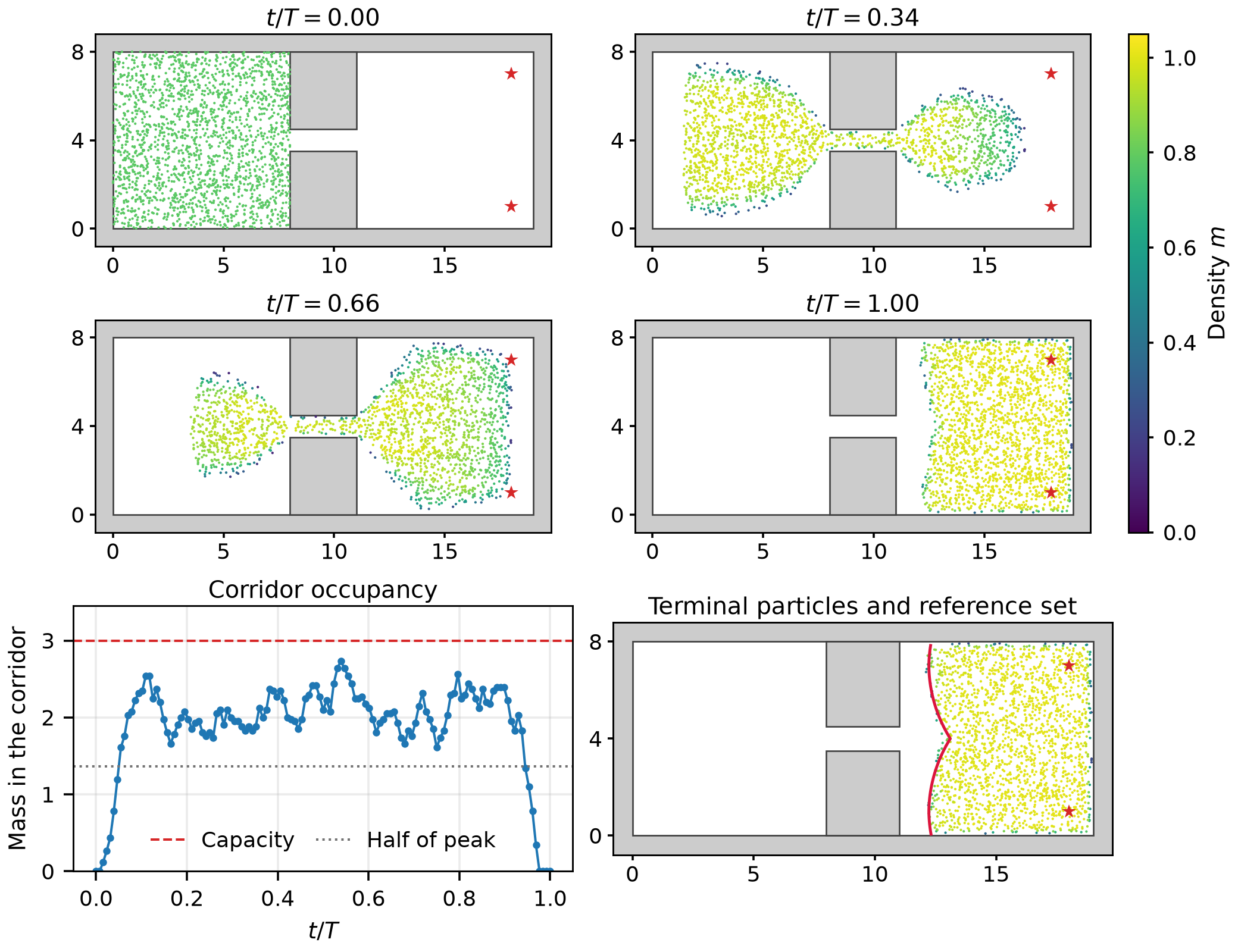}
  \caption{Corridor with a density-cap penalty at $T=600$. The cap is
  $10^{-3}$ in the gray regions. Top: density along the flow. Bottom left:
  corridor occupancy ($2{,}048$ particles) and capacity. Bottom right:
  terminal particles and the
  boundary of the complementarity reference $\{\Phi\le c^\ast\}$, whose
  cap-weighted area is $50$.}
  \label{fig:corridor}
\end{figure}

The computation at $T=600$ is initialized by a continuation in the horizon
($T=15$ and $T=60$, with $32$ time steps). At $T=600$ we increase $\lambda$
in stages at a fixed learning rate, starting each stage from the result of
the previous one. Table~\ref{tab:corridor} reports the values at the end of
each stage; its last row is the final model, obtained by further
optimization with a decaying learning rate at $\lambda=20$, $40$ and $100$
in turn. For Table~\ref{tab:corridor}, we evaluate densities and masses at the time nodes along $2{,}048$ trajectories. The determinant barrier is inactive throughout the continuation
(Table~\ref{tab:corridor}).

At the final weight $\lambda_{\rm eff}=60000$, the largest $99$th percentile
of the density over the time nodes is $1.012$ and the largest density on any
particle is $1.018$ (Table~\ref{tab:corridor}), which is $1.8\%$ above the
free-space cap; both occur at the terminal node. No particle lies in the
wall slab or outside the rectangle at a time node. The corridor occupancy,
computed with $20{,}000$ particles, has mean $1.90$ and maximum $2.38$, close to
the capacity $2.30$ of the smoothed cap. By the end of the simulation, no mass remains in either the corridor or the left room
(Figure~\ref{fig:corridor}). At the terminal
time, $98.7\%$ of the mass lies in the predicted sublevel set and $100.0\%$
lies in $\{\Phi\le c^\ast+0.31\}$, the set enlarged by the kinetic scale; the
median of $m/c$ inside the set is $1.002$. The Wasserstein-1 distance
between the computed and predicted distributions of $\Phi(\x^N)$ is
$0.031$.

Over three random seeds, the largest $99$th percentile of the density ranges
from $1.012$ to $1.014$, the fraction of the horizon during which the
corridor occupancy exceeds half its peak from $0.884$ to $0.899$, and the
terminal $W_1$ distance from $0.025$ to $0.031$. In every run, no particle
lies in the wall slab or outside the rectangle at a time node, and all
determinants are positive. We report the run with the lowest objective.

We evaluate the final model at $16$ equally spaced
points within every time step, using $2{,}048$ newly sampled particles.
Checks at the time nodes missed some density-cap violations. For $27\%$ of these
particles, the density exceeded the cap by more than $5\%$ inside at least one time step
without exceeding that threshold at either endpoint. The cap
holds at $99.6\%$ of all interior samples, but the largest ratio $m/c$ is
about $18$ and occurs inside a wall region.
All determinants at the interior points are positive.
The example thus shows both sides of the approach. The penalty acts on
the density carried by the flow map and keeps it close to the cap at the time
nodes, but a constraint imposed only at the nodes does not control the
density between them.

\section{Conclusion and future directions}\label{sec:discussion}

In this paper, we developed a variational Lagrangian method for
potential mean-field games based on the displacement
parameterization of the flow map. The continuity equation is
incorporated into the kinematics, and the population density
is evaluated directly from the Jacobian determinant of the
discrete flow map. We established a sufficient condition for
global invertibility of the discrete flow maps and discussed
the relation between the Eulerian and Lagrangian variational
formulations, particularly the role of Eulerian convexity in
establishing global optimality of stationary flow maps.

Through analytical and numerical examples, we investigated
different aspects of the proposed discretization.
Problems with exact affine and non-affine flow maps were used
to examine the accuracy of the computed maps and the associated
densities. For problems with Gaussian-kernel repulsion, we
showed that nondegenerate affine paths can be improved by
explicit nonlinear perturbations while preserving global
invertibility. Even with Gaussian initial data and a Gaussian
terminal target, restricting all node marginals to the Gaussian
family leads to a strictly larger minimum of the discrete action.
The numerical results show that the computed flow maps attain lower
action values than the best affine paths.
We also explored the use of the Lagrangian formulation for
a coupled nonlocal problem in ten dimensions and crowd motion with
penalized density constraints.

The sufficient condition for global invertibility established
in this paper is not explicitly enforced during numerical
optimization. How to control the regularity of the computed
flow maps remains an open question. Further analysis is also
needed to understand the effects of time discretization,
flow-map approximation, quadrature, and optimization on the
numerical solutions. For density-constrained problems, an
additional question is how to incorporate density constraints
between consecutive time nodes into the discrete variational
formulation.

\renewcommand{\appendixpagename}{Appendix}
\begin{appendices}

\section{Analytical comparison paths and bounds}\label{app:nonlocal-comparators}

\paragraph{Affine family.}
For the data of Section~\ref{sec:nonlocal-2d}, write $S_n=M_nM_n^\top$.
The minimum kinetic cost between consecutive Gaussian marginals is their
squared Wasserstein distance divided by $2\tau$. Its covariance contribution
is the squared Bures distance; see, for example, \cite{bhatia2017bures}.
In two dimensions the two required formulas are
\begin{align}
 d_B^2(S,T)&=\tr(S)+\tr(T)
 -2\sqrt{\tr(ST)+2\sqrt{\det S\det T}},\\
 \frac12\E[W(\bm\xi-\bm\xi')]&=\det(I+SA)^{-1/2},
 \qquad \bm\xi,\bm\xi'\ \hbox{i.i.d.\ Gaussian with covariance }S.
\end{align}
We optimize the Cholesky factors of the covariances with L-BFGS in double
precision, starting from three initial paths. The mean path minimizes a
separate quadratic problem, formed by its kinetic and terminal costs. Let $T_n$ be the symmetric positive definite matrix for optimal transport between consecutive
centered Gaussian marginals. Setting $M_{n+1}=T_nM_n$ gives an affine particle path that attains
the kinetic cost of the covariance path. Since $(1-s)I+sT_n\succ0$ for $s\in[0,1]$, the
lifted path is nondegenerate in the sense of
Proposition~\ref{prop:affine-descent}. The three runs agree to within
$4\times10^{-12}$ in the objective.

\paragraph{Gaussian-family lower bound.}
The covariance objective is convex: the squared Bures term is the minimum
of $\tr(S+T)-2\tr(C)$ subject to
$\left(\begin{smallmatrix}S&C\\C^\top&T\end{smallmatrix}\right)\succeq0$,
the terminal Gaussian covariance KL is convex, and the interaction is
log-convex. If $U$ is a feasible cost, any better path satisfies
\[
 \tr S_n\le R_n:=\bigl(\sqrt2+\sqrt{2t_n U}\bigr)^2.
\]
This follows from the triangle inequality for the lifted matrices and the
kinetic bound. Let $\Phi$ denote the covariance objective and $\Gamma_n$ its
symmetric gradients at the computed path $S^*$; convexity then gives the
lower estimate
\[
 \inf_S\Phi(S)\ge\Phi(S^*)-\sum_{n=1}^N\tr(\Gamma_nS_n^*)
             +\sum_{n=1}^N R_n\min\{\lambda_{\min}(\Gamma_n),0\}.
\]
Adding the minimal cost of the mean path and evaluating the right-hand side
in interval arithmetic, as described below, gives the lower bound
$14.83887982$ for the Gaussian family; the optimized path has cost
$14.83890663$. The bound
covers every path whose marginals are all Gaussian, not only affine paths:
the kinetic term of any such path is at least the sum of the squared
Wasserstein distances between consecutive marginals divided by $2\tau$,
which affine optimal transports attain, and the interaction and terminal
terms depend on the marginals alone.

\paragraph{Descent direction.}
Let $\bm u=M_n\X$ and let $\bm Y'\sim\mathcal N(0,S_n)$ be independent of
$\X$. The Gaussian convolution
\[
 \E\exp\bigl(-(\bm u-\bm Y')^\top A(\bm u-\bm Y')/4\bigr)
 =\det(I+S_nA/2)^{-1/2}\exp(-\bm u^\top C_n\bm u/2),
 \qquad C_n=(2A^{-1}+S_n)^{-1},
\]
differentiated in $\bm u$, together with
$\nabla W(\bm z)=-A\bm z\exp(-\bm z^\top A\bm z/4)$ and $\tau=1/N$, gives
the interaction gradient \eqref{eq:interaction-gradient} in the form used in
the proof of Proposition~\ref{prop:affine-descent}:
\begin{align*}
 \bm g_n(\X)&=-c_nC_nM_n\X\exp(-\X^\top Q_n\X/2),&
 Q_n&=M_n^\top C_nM_n,&
 c_n&=\frac{2\lambda_W}{N}\det(I+S_nA/2)^{-1/2}.
\end{align*}
The Gaussian moment
$D_n=\E[\X\X^\top e^{-\X^\top Q_n\X/2}]=\det(I+Q_n)^{-1/2}(I+Q_n)^{-1}$
gives the affine projection, and
\[
 \bm\eta_n(\X)=c_nC_nM_n\bigl[\X\exp(-\X^\top Q_n\X/2)-D_n\X\bigr].
\]
Under the source Gaussian, $\E\bm\eta_n=0$ and $\E[\bm\eta_n\X^\top]=0$.
The Gram matrix is also a Gaussian moment: with $B_n=c_nC_nM_n$,
\[
 K_{nm}=\E\langle\bm\eta_n,\bm\eta_m\rangle
 =\tr\Bigl(B_n\bigl[\E\bigl(\X\X^\top e^{-\X^\top(Q_n+Q_m)\X/2}\bigr)-D_nD_m\bigr]B_m^\top\Bigr).
\]

\paragraph{Time coupling.}
We use $G=I$ for the nodewise direction and $G=H^{-1}$ for the time-smoothed direction,
where $H=\tau^{-1}L$ is the Hessian of the kinetic term with respect to the interior node maps.
Here $L$ is the tridiagonal matrix of order $N-1$ with diagonal $2$ and off-diagonal
$-1$; explicitly,
\[
 G_{nm}=\tau\,\frac{\min(n,m)\,\bigl(N-\max(n,m)\bigr)}{N},
 \qquad 1\le n,m\le N-1.
\]
For this coupling $\bm\zeta=G\bm\eta$ is the Newton direction of the kinetic
quadratic form with linearized interaction, on affine-orthogonal perturbations, so the quadratic kinetic
coefficient $\frac1{2\tau}\sum_n\E|\bm\zeta_{n+1}-\bm\zeta_n|^2=\frac12\tr(GK)$
is half the first-variation slope $\tr(GK)$ of
\eqref{eq:affine-descent-slope}; in the computed instance $\tr(GK)=0.888628$
and the kinetic coefficient is $0.444314$.

\paragraph{Invertibility constants.}
Writing $\varphi_n(\X)=\X^\top Q_n\X/2$, the derivative is
\[
 D\bm\eta_n(\X)=c_nC_nM_n\bigl[e^{-\varphi_n(\X)}(I-\X\X^\top Q_n)-D_n\bigr],
\]
so
\begin{equation}\label{eq:eta-derivative-bound}
 \|D\bm\eta_n(\X)\|_2\le
 c_n\bigl(\|C_n\|_2\|M_n\|_2+\|C_nM_nD_n\|_2\bigr)=:\ell_n
 \qquad\text{for all }\X,
\end{equation}
as the following factorization shows. Set $\bm z=C_n^{1/2}M_n\X$. Since
$Q_n=M_n^\top C_nM_n$, differentiation gives
\[
 D\bigl(C_nM_n\X e^{-\varphi_n(\X)}\bigr)
 =C_n^{1/2}\bigl[e^{-|\bm z|^2/2}(I-\bm z\bm z^\top)\bigr]
  C_n^{1/2}M_n.
\]
The middle matrix has operator norm at most one, because
$e^{-r/2}\max\{1,|1-r|\}\le1$ for every $r\ge0$.
Its contribution to $\|D\bm\eta_n\|_2$ is therefore at most
$c_n\|C_n\|_2\|M_n\|_2$; the linear term contributes at most
$c_n\|C_nM_nD_n\|_2$. This proves
\eqref{eq:eta-derivative-bound} for every positive definite $C_n$,
with the displayed constants $\ell_n$. For either time coupling used here,
$G=I$ or $G=H^{-1}$, the entries of $G$ are nonnegative, and hence
$\|D\bm\zeta_n\|_2\le\sum_mG_{nm}\ell_m$. On the interpolated segment between
nodes $n$ and $n+1$, the affine part
$(1-s)M_n+sM_{n+1}=\bigl((1-s)I+sT_n\bigr)M_n$ has smallest singular value at
least $\sigma_{\min}(M_n)\min\{1,\lambda_{\min}(T_n)\}$. The amplitude times
the larger of the two nodal derivative bounds, divided by this lower bound,
is the contraction constant in the proof of
Proposition~\ref{prop:affine-descent}; its maximum over segments is the
normalized Lipschitz bound reported below, and any value below $1$ gives
global invertibility of every node map and every interpolant.

\paragraph{Amplitudes and costs.}
For the nodewise direction, we compared six amplitudes and selected
$\varepsilon=0.4213487195$, for which the normalized Lipschitz bound is
$0.8$. For the time-smoothed direction, $\varepsilon=0.5254583534$ is the
amplitude at which the normalized Lipschitz bound equals $0.8$. With
Gaussian quadrature of order $80$ per source coordinate, the costs of the
nodewise and time-smoothed paths are $14.74011478$ and $14.55148439$,
respectively; increasing the order from $64$ to $80$ changes each cost by
less than $4\times10^{-12}$.

\paragraph{Interval bounds.}
The bounds in Corollary~\ref{cor:certified-gap} are obtained by evaluating
the construction above in interval arithmetic with directed rounding
(mpmath, $80$ decimal digits), starting from the double-precision problem data supplied with the code.
For $G=H^{-1}$, the curvature bound used below is
\[
 \bar\kappa=\tr(GK)+2e^{-3/2}\lambda_W\tau
 \sum_{n=1}^{N-1}\E\bigl[\bm\zeta_n^\top A\bm\zeta_n\bigr].
\]
Indeed, $D^2W(\bm z)\preceq2e^{-3/2}A$: with
$\bm y=A^{1/2}\bm z/\sqrt2$, the largest eigenvalue of
$e^{-|\bm y|^2/2}(\bm y\bm y^\top-I)$ is at most $2e^{-3/2}$.
The kinetic second derivative is $\tr(GK)$, and independence and
$\E\bm\zeta_n=0$ reduce the pairwise quadratic term to twice the
single-particle expectation $\E[\bm\zeta_n^\top A\bm\zeta_n]$. The displayed
bound therefore holds along the
whole perturbation segment and is evaluated by the Gaussian moments above.
For the amplitude
$\varepsilon=2/5$ the interval calculation gives the Gaussian-family lower bound
$14.83887982$ and the second-order bound
\[
 \cJ_\tau(\x_{\rm aff}+\varepsilon\bm\zeta)
 \le\cJ_\tau(\x_{\rm aff})-\varepsilon\,\tr(GK)+\tfrac12\varepsilon^2\bar\kappa
 \le14.65867063,
\]
where $\tr(GK)\ge0.88862777$ and $\bar\kappa\le2.19018881$. The normalized
Lipschitz bound is $0.60899213$, and the gap below the Gaussian family is
therefore at least $0.18020920$. The second-order bound is conservative:
at the amplitude $\varepsilon=0.5254583534$ it gives $14.67433241$, whereas
the quadrature value is $14.55148439$.

\section{Details of the numerical experiments}\label{app:numerical-details}

\subsection{Nonlocal training and evaluation}\label{app:training-protocol}

The displacement network has tanh activations, width $64$ and depth $3$. It has $8706$ parameters and is initialized at random,
with final-layer scale $0.05$. We minimize the paired Stein objective
\eqref{eq:paired-gaussian-objective} with Adam in double precision, using
gradient clipping at norm $10$ and no weight decay. At each update, we draw
$1024$ source pairs from a freshly randomized Sobol sequence. Training runs for $4000$ updates without resetting the
optimizer: the learning rate is $10^{-3}$ for the first $2400$ updates,
$3\times10^{-4}$ for the next $800$ and $10^{-4}$ for the last $800$. The
determinant barrier \eqref{eq:det-barrier} has weight $5$ and is averaged
over time steps and particles. For $s<\delta=10^{-2}$, the tangent continuation is
$\log_{\rm safe}(s)=\log\delta+(s-\delta)/\delta$. The barrier is inactive
throughout both runs.
For each run in Table~\ref{tab:nonlocal-standalone}, we evaluate the final
iterate with the raw estimator on eight independent sets of $16384$ source pairs.

\paragraph{Matched comparison.}\label{app:comparison-provenance}
For the runs in Table~\ref{tab:nonlocal-matched}, both solvers use Adam and the same three initialization seeds. The displacement-based solver uses the paired Stein estimator
with an initial learning rate of $0.03$. The spline flow uses the raw
estimator with an initial learning rate of $0.003$. The
learning rate decays by factors $0.3$ and $0.1$ at $60\%$ and $80\%$ of the
budget. Final objectives are evaluated on eight independent sets of $32768$
source pairs with an affine control variate.

\paragraph{Estimator comparison.}\label{app:estimator-comparison}
A run trained with the raw estimator \eqref{eq:gaussian-kl-expanded} for
$2000$ updates reaches $14.5571\pm0.0006$. A run
trained with the paired Stein estimator from the same initialization reaches
$14.5444\pm0.0007$.

\subsection{Entropy calibration}\label{app:calibration}

For the entropy problem of Section~\ref{sec:entropic-validation}, the
continuum reference is Gaussian. On the $N=16$ grid we also minimize the
discrete action over isotropic-affine maps
$\x^n(\X)=\bm m^n+\sigma^n\X$. This restricted problem is strictly convex
for $\sigma^n>0$ and has a unique minimizer, used as the discrete reference solution.
This reference solution is the global minimizer of the discrete action over all node
maps, although the entropy is not convex in the flow map for $d\ge2$. For node
maps $\bm y^n$ with $\bm y^0=\mathrm{id}$, let $\bm m^n$ be the mean of
$\bm y^n(\X)$ and $(\sigma^n)^2=d^{-1}\,\E|\bm y^n(\X)-\bm m^n|^2$. Then
\begin{align*}
 \E|\bm y^{n+1}-\bm y^n|^2&\ge|\bm m^{n+1}-\bm m^n|^2+d\,(\sigma^{n+1}-\sigma^n)^2,\\
 \int\rho^n\log\rho^n\,\dd\x&\ge-\frac d2\log\bigl(2\pi e\,(\sigma^n)^2\bigr),\\
 \E|\bm y^N-\bm c|^2&=|\bm m^N-\bm c|^2+d\,(\sigma^N)^2,
\end{align*}
by the reverse triangle inequality in $L^2(\rho_0)$ and because the isotropic
Gaussian maximizes the differential entropy for a given mean and total
variance. The right-hand sides depend only on $(\bm m^n,\sigma^n)$, and all
three relations are equalities for $\bm y^n(\X)=\bm m^n+\sigma^n\X$. The
discrete action of any path is therefore at least the minimum of the
restricted problem. With $T=1$ and the left-endpoint rule, the minimizer has
$\bm m^n=t_n\,q_T\bm c/(1+q_T)$ and
\[
 \sigma^{n+1}-2\sigma^n+\sigma^{n-1}=-\frac{\beta\tau^2}{\sigma^n}
 \quad(1\le n\le N-1),
 \qquad\sigma^0=1,
 \qquad\frac{\sigma^N-\sigma^{N-1}}{\tau}=-q_T\,\sigma^N,
\]
the discrete counterpart of the equation for $\sigma(t)$ in
Section~\ref{sec:entropic-validation}. The same reduction applies to the
linear--quadratic problem \eqref{eq:lq-cost}, whose running cost equals
$\frac q2\,d\,(\sigma^n)^2$ for every path. Its exact discrete solution is
isotropic affine, with the same means and with the right-hand side of the
first equation replaced by $q\tau^2\sigma^n$.
In Table~\ref{tab:entropy-detail}, errors relative to the continuum solution
include time-discretization error.
For the trained flow, we define the terminal scale by
\[
  \widehat{\sigma}^N=\frac1d\sum_{j=1}^d\mathrm{sd}(x^{N,(j)}).
\]

\begin{table}[!htbp]
  \centering
  \footnotesize
  \begin{tabular}{lcccc}
\toprule
$\beta$ & traj.\ RMS vs. & traj.\ RMS vs. & traj.\ max vs. & Terminal scale \\
 & continuum solution & discrete comparator & discrete comparator & continuum / discrete / trained \\
\midrule
$0$ & $0.015\%$ & $0.015\%$ & $0.9\%$ & $0.3333$ / $0.3333$ / $0.3347$ \\
$1$ & $0.779\%$ & $0.126\%$ & $3.0\%$ & $0.5491$ / $0.5333$ / $0.5352$ \\
$5$ & $2.075\%$ & $0.358\%$ & $8.3\%$ & $0.9836$ / $0.9429$ / $0.9463$ \\
\bottomrule
\end{tabular}

  \caption{Entropy problem in $d=2$: trajectory errors against the
  continuum solution and the restricted discrete comparator on the $N=16$
  grid. Maximum errors are Euclidean errors relative to the RMS Euclidean
  displacement.}
  \label{tab:entropy-detail}
\end{table}

For the dimension sweep, the terminal anchor is
$\bm c_d=\sqrt{5/d}(1,\ldots,1)$. The problem factorizes across coordinates:
the reference for the scale $\sigma(t)$ is the same in every dimension, and
the mean follows the anchor. The two $d=2$ anchors used here and in
Section~\ref{sec:entropic-validation} have norm $\sqrt5$, so the two problems
differ by a rotation. We evaluate all actions in Table~\ref{tab:calibration}
using exact determinants, including those of models trained with a one-probe
Hutchinson trace estimator.

\begin{table}[!htbp]
  \centering
  \footnotesize
  \begin{tabular}{llrrr}
\toprule
$d$ & backend & \multicolumn{2}{c}{signed gap ($10^{-2}$\% of total cost magnitude)} & traj.\ RMS \\
\cmidrule(lr){3-4}
 &  & vs.\ population comparator & vs.\ same-sample comparator & (\%) \\
\midrule
$2$ & exact & $-0.84$ & $+0.04$ & $0.12$ \\
$5$ & exact & $-4.18$ & $+0.34$ & $0.27$ \\
$10$ & exact & $-0.82$--$-0.64$ & $+0.61$--$+0.79$ & $0.49$--$0.53$ \\
$10$ & Hutchinson ($1$ probe) & $-0.56$--$-0.41$ & $+0.88$--$+1.02$ & $0.67$--$0.70$ \\
\bottomrule
\end{tabular}

  \caption{Entropy calibration at $\beta=1$ and $N=16$. Signed gaps
  compare the trained action with the isotropic-affine discrete comparator,
  using its exact population value or reevaluating it on the same samples.
  Shared samples reduce integration noise in the paired action difference.
  Ranges at $d=10$ span three seeds.}
  \label{tab:calibration}
\end{table}

For $d=10$ and $\beta=1$, increasing $N$ from $16$ to $32$ at $8000$
training iterations changes the RMS trajectory error from $0.49\%$ to
$0.51\%$, and $16000$ iterations at $N=32$ reduce it to $0.40\%$.
We hold the field trained with the trace approximation at $N=16$ fixed
and refine the evaluation grid from $N=16$ to $N=32$.
The mean terminal signed bias of
$\sum_{n=0}^{N-1}\tau\,\tr\nabla\Uvec_\theta^n(\x^n)$ relative to the
exact accumulated log-Jacobian decreases from $+0.215$ to $+0.115$.
Training with a one-probe Hutchinson trace estimator gives RMS trajectory
errors $0.17$--$0.20$ percentage points above those of training with exact
determinants, for the same seeds.

\subsection{Computational cost of exact Jacobians}\label{app:computational-cost}

We measure computational cost on the Gaussian-to-mixture transport
benchmark of \cite{huang2023bridging}. The source is $\mathcal N(0,0.3I_d)$ and the
target is the equally weighted mixture of eight Gaussians with covariance
$0.3I_d$ and means
$\bm m_i=4\cos(\pi i/4)\bm e_1+4\sin(\pi i/4)\bm e_2$.
We use $T=1$, $\cF=0$, and
$\cG[\rho]=\tfrac52\,\mathrm{KL}(\rho\|\rho_{\mathrm{tar}})$ in
\eqref{eq:lagrangian-action}; the implemented objective is twice this action.
For every $d$, only the first two coordinates require transport.
We thus measure how computational cost varies with the ambient dimension
while keeping the active dimension fixed. The width-$128$, depth-$3$ network uses $N=16$, $M=2048$, and
exact per-step determinants, with the same optimization budget across
dimensions. On one RTX~6000 Ada, iteration time rises from $0.074$\,s at
$d=2$ to $0.534$\,s at $d=100$, and peak memory from $0.4$ to $14.6$\,GiB.
Particle-Jacobian storage scales as $O(MNd^2)$ and limits the particle
count at $d=100$.

\subsection{Terminal KL divergence estimates}\label{app:repulsive}

For each model in Table~\ref{tab:coupled}, we use $M=20000$ initial samples
$\X_i\sim\rho_0$. Let $\widehat{\bm m}$ and $\widehat C$ be the sample mean
and covariance of the terminal positions $\x^N(\X_i)$. We compute
\begin{equation}\label{eq:density-diagnostics}
\begin{aligned}
 K_{\rm plug} &= \frac1M\sum_{i=1}^M
 \bigl[\log\rho_0(\X_i)-\log J^N(\X_i)-\log\rho_{\mathrm{tar}}(\x^N(\X_i))\bigr],\\
 \widehat K_{\rm mom,adj}
 &= \mathrm{KL}\bigl(\mathcal N(\widehat{\bm m},\widehat C)\,\|\,\rho_{\mathrm{tar}}\bigr)
 -\frac{p}{2M},\qquad p=d+\frac{d(d+1)}2.
\end{aligned}
\end{equation}
When the terminal map is globally injective, $K_{\rm plug}$ estimates
$\mathrm{KL}(\rho_\theta^N\,\|\,\rho_{\mathrm{tar}})$ by \eqref{eq:terminal-kl}.
We divide the samples into $20$ equal blocks and estimate the standard error
of $K_{\rm plug}$ as the standard deviation of the block means divided by $\sqrt{20}$.
Subtracting $p/(2M)$ corrects the leading bias of the fitted-Gaussian estimate
when the terminal law is Gaussian. For other laws the leading bias
depends on the fourth moments, so the correction is approximate. The adjusted
value can be negative. The two estimates measure different quantities.
Since the target is Gaussian,
$\mathrm{KL}(\rho^N\|\rho_{\mathrm{tar}})=\mathrm{KL}(\rho^N\|Q)+\mathrm{KL}(Q\|\rho_{\mathrm{tar}})$,
where $Q$ is the Gaussian with the mean and covariance of $\rho^N$, and the
fitted-Gaussian estimate targets only the second term.

\end{appendices}

\section*{Acknowledgments}
Y.~Wang was partially supported by the National Science Foundation under
grant DMS-2410740.

\section*{Code and data availability}
Code, exact benchmark inputs, trained weights, verification scripts,
and reproduction instructions will be provided at
\url{https://github.com/siting6/lagrangian-flowmap-mfg}.

\section*{Declaration of generative AI and AI-assisted technologies in the writing process}

During the preparation of this work the authors used Claude (Anthropic) and Codex (OpenAI) in order to assist with drafting and editing the manuscript and with the development of the numerical experiment code. After using these tools, the authors reviewed and edited the content as needed and take full responsibility for the content of the publication.

\bibliographystyle{unsrt}
\bibliography{references}

\end{document}